\documentclass[11pt,a4paper]{article}
\usepackage[T1]{fontenc}
\usepackage[utf8]{inputenc}
\usepackage{amsmath,amssymb,amsthm,mathtools}
\usepackage[noBBpl]{mathpazo}
\usepackage{helvet}
\usepackage{courier}
\usepackage{microtype}
\usepackage[left=30mm,right=30mm,top=28mm,bottom=28mm,headheight=23pt,
            headsep=6mm,footskip=12mm]{geometry}
\usepackage{xcolor,graphicx,fancyhdr,titlesec,caption}
\usepackage[unicode,bookmarksnumbered,bookmarksopen=true]{hyperref}
\definecolor{inkblue}{HTML}{122F49}
\definecolor{linkteal}{HTML}{00626B}
\definecolor{hairline}{HTML}{9CB3C5}
\hypersetup{pdftitle={The limiting distribution of zeta paths},
 pdfauthor={Zikang Dong, Bin Feng, and Ruihua Wang},
 pdfsubject={Functional limit laws for Dirichlet polynomials, Fresnel integrals, and variation},
 colorlinks=true,citecolor=linkteal,linkcolor=linkteal,urlcolor=linkteal}
\renewcommand{\headrule}{\hbox to\headwidth{\color{hairline}\leaders\hrule height .4pt\hfill}}
\titleformat{\section}{\color{inkblue}\Large\bfseries}{\thesection}{.65em}{}
\titleformat{\subsection}{\color{inkblue}\large\bfseries}{\thesubsection}{.65em}{}
\titlespacing*{\section}{0pt}{3.2ex plus 1ex minus .6ex}{1.5ex plus .3ex}
\titlespacing*{\subsection}{0pt}{2.4ex plus .7ex minus .4ex}{.95ex plus .2ex}
\allowdisplaybreaks[1]
\newtheorem{theorem}{Theorem}[section]
\newtheorem{corollary}[theorem]{Corollary}
\newtheorem{lemma}[theorem]{Lemma}
\newtheorem{proposition}[theorem]{Proposition}
\theoremstyle{remark}
\newtheorem*{remark}{Remark}
\numberwithin{equation}{section}
\newcommand{\E}{\mathbb{E}}
\newcommand{\Prob}{\mathbb{P}}
\newcommand{\W}{\mathcal{W}}
\newcommand{\V}{\mathcal{V}}
\newcommand{\A}{\mathcal{A}}
\newcommand{\G}{\mathcal{G}}
\newcommand{\R}{\mathbb{R}}
\newcommand{\C}{\mathbb{C}}
\newcommand{\Torus}{\mathbb{T}}
\newcommand{\arxivref}[1]{\href{https://arxiv.org/abs/#1}{arXiv:#1}}

\newcommand{\FigOne}{%
\begin{figure}[tbp]
\centering
\resizebox{.985\linewidth}{!}{\ZetaPlotOne}
\caption{The first stationary point at $t=3T/2$. The left panel shows the
real part of $\tfrac12+e^{-i\theta(t)}(\widetilde S_{Tu}(t)-
\widetilde S_{a_1}(t))/d(t)$, with $d$ and $\theta$ as in \eqref{eq:3.1}.
The right panel shows the limiting arc $B(v)$ in the local coordinate
$v=w_1(x)$. The two marked points correspond to $v=\pm1$.}
\label{fig:1}
\end{figure}}
\newcommand{\FigTwo}{%
\begin{figure}[htbp]
\centering
\resizebox{.975\linewidth}{!}{\ZetaPlotTwo}
\caption{Five jumps and their corresponding arcs, labeled by $k$. We
take $N=5$, $U=\pi/2$, $X(2)=e^{i\pi/6}$, $X(3)=e^{-i\pi/3}$ and
$X(5)=e^{-i\pi/4}$, and divide out $D$. The left panel shows the real
part of the step function up to $u=0.30$. The dashed chords on the right
give the displacements $X(k)/k$ in the complex plane.}
\label{fig:2}
\end{figure}}

\ifdefined\pdfliteral
  \def\ZetaStroke#1{\pdfliteral{q #1 Q}}
\else
  \ifdefined\pdfextension
    \def\ZetaStroke#1{\pdfextension literal {q #1 Q}}
  \else
    \def\ZetaStroke#1{}
  \fi
\fi

\newcommand{\ZetaPlotOne}{%
\begingroup\setlength{\unitlength}{1bp}%
\endgroup}

\begin{document}
\thispagestyle{plain}
\begin{center}
{\color{inkblue}\fontsize{21.3}{25}\selectfont\bfseries
The limiting distribution of zeta paths\par}
\vspace{.65em}
{\large\scshape Zikang Dong, Bin Feng, and Ruihua Wang\par}
\end{center}

\begin{list}{}{\setlength{\leftmargin}{1.5em}\setlength{\rightmargin}{1.5em}%
  \setlength{\topsep}{.6em}}
\item\small\textbf{Abstract.}\enspace
For $t$ uniform on $[T,2T]$, we study the polygonal path of
$T^{-1/2}\sum_{n\le uT} n^{it}$, $0\le u\le1$. If $\rho_T\colon[0,1]\to[0,1]$
are increasing homeomorphisms independent of $t$, the paths composed
with $\rho_T$ have no tight subsequence in the uniform topology.
A change of time depending on $t$ yields a continuous limit formed by
concatenating Fresnel arcs with random completely multiplicative
coefficients. For each $r>2$ the quadratic Wasserstein distance in the
$r$-variation norm is $O_r((\log T\log\log T)^{-1/2})$. We obtain the
same rate for the distribution function of the maximum modulus,
uniformly in the threshold. Each limiting arc has infinite
$2$-variation. The squared $2$-variation of the finite path differs
from $(c_*t/(24T))\log T$ by a term bounded in $L^1$, where
$c_*=\max_{z>0}4\sin^2(z/2)/z$. The mean squared variation is $(c_*/16)\log T+O(1)$.
On the original time scale the paths converge in law to a càdlàg
process in every fixed $L^p$, $1\le p<\infty$, jointly with evaluations
at finitely many fixed times. A parametrized graph retains the order
of traversal at each jump and satisfies the same Wasserstein bound
in $r$-variation.
\end{list}

\noindent{\small\textbf{Keywords.} Dirichlet polynomials, random multiplicative functions,
Fresnel integrals, variation.\par}
\smallskip
\noindent{\small\textbf{2020 Mathematics Subject Classification.}
11M06, 11L07, 60F17, 42B25.\par}

\section{Introduction}\label{sec:1}
Let $T$ tend to infinity through the positive integers. Give $[T,2T]$
normalized Lebesgue measure and denote its coordinate by $t$. Write
\[
 S_x(t)=\sum_{1\le n\le x}n^{it},\qquad
 \widetilde S_x(t)=S_x(t)+\{x\}(\lfloor x\rfloor+1)^{it}.
\]
Our object is the random element of $C([0,1],\C)$ given by
\begin{equation}\label{eq:1.1}
 Z_T(u)=T^{-1/2}\widetilde S_{Tu}(t),\qquad 0\le u\le1 .
\end{equation}
We call this polygonal curve a \emph{zeta path}. The weights have modulus
one throughout. The partial sums of $\zeta(1/2+it)$ have a different
normalization.

A partial sum traces a curve whose shape can retain arithmetic information
lost on taking its final value. Kowalski and Sawin \cite{KS} studied such
curves for exponential sums. For nonprincipal characters modulo a prime,
Hussain \cite[Theorem~1.3]{Hussain} proved convergence in law in the
uniform topology for each parity. Hussain and Lamzouri
\cite[Theorem~1.2]{HL} obtained a continuous limit for Legendre paths as
the prime varies. In those theorems the cutoff enters through a continuous
Fourier kernel. For $n^{it}$ the phase derivative passes through integral
multiples of $2\pi$.

Indeed, near $a_k=t/(2\pi k)$ the linear term of $t\log n$ contributes
a constant phase modulo $2\pi$ at integer $n$. For fixed $k$, a displacement
of order $\sqrt T/k$ in the summation variable produces an excursion of
order $1/k$ in \eqref{eq:1.1}. Its duration in $u$ tends to zero.
A local coordinate at each $a_k$ recovers the shape of the excursion,
as illustrated in Figure~\ref{fig:1}.

Dong, Zhao and Zhou \cite[\S2 and Appendix~A]{DZZ} identified this shape
and proved a limiting law for $\max_{x\le T}|S_x(t)|/\sqrt T$.
Their stationary phase calculation gives the local Fresnel expansion,
and the limiting maximum is a supremum over the random arcs below.
We retain the order of these arcs, their common complex phase and their
locations in the original time variable. This yields a quantitative
comparison of the path laws. We also determine the critical variation up
to a bounded error in mean absolute value. For this last problem one
must optimize over disjoint increments on both sides of each stationary
point, including increments that cross the boundaries between successive
points.

\subsection{The limiting curve and the choice of time}
Put
\begin{equation}\label{eq:1.2}
 B(v)=\frac{e^{i\pi/4}}{\sqrt{2\pi}}\int_{-\infty}^v e^{-iy^2/2}\,\mathrm{d}y,
 \quad h(v)=\frac12+\frac{\arctan v}{\pi},
 \quad F(r)=B(h^{-1}(r)).
\end{equation}
Here $0<r<1$. The improper Fresnel integral gives a continuous extension
with $F(0)=0$ and $F(1)=1$. For $k\ge1$ define
\begin{equation}\label{eq:1.3}
 q_k=1/k,\qquad I_k=[q_{k+1},q_k],\qquad
 r_k(s)=\frac{s-q_{k+1}}{q_k-q_{k+1}}\quad(s\in I_k).
\end{equation}
From left to right the indices $k$ decrease.

Let $U$ be uniform on $[1,2]$. Let $W$ and the $X(p)$, indexed by primes
$p$, be uniform on $\Torus=\{z\in\C:|z|=1\}$, all independent of one
another and of $U$. Extend $X$ completely multiplicatively, with $X(1)=1$.
Set $D=W\sqrt{U/(2\pi)}$. The limiting curve starts at $Y(0)=0$ and
follows the arcs
\begin{equation}\label{eq:1.4}
 Y(s)=D\left(\sum_{m>k}\frac{X(m)}m+\frac{X(k)}k F(r_k(s))\right),
 \qquad s\in I_k .
\end{equation}
The formulas agree at common endpoints. We prove convergence of the series
and continuity at zero in Section~\ref{sec:2}. The displacement on $I_1$
is $D$. More generally, the successive displacements determine $X(k)$
once $D$ is known.

To specify the change of time, put
\begin{equation}\label{eq:1.5}
 b_0=T,\qquad b_k=\frac{t}{2\pi(k+1/2)},\qquad
 w_k(x)=\frac{2\pi kx-t}{\sqrt t}\quad(k\ge1).
\end{equation}
On $I_k$ let $x_t(s)$ be the unique solution of
\begin{equation}\label{eq:1.6}
 h(w_k(x_t(s)))=(1-r_k(s))h(w_k(b_k))+r_k(s)h(w_k(b_{k-1})).
\end{equation}
Thus $x_t$ runs from $b_k$ to $b_{k-1}$. Set $x_t(0)=0$ and define
\[
 U_T=t/T,\qquad \lambda_T(s)=x_t(s)/T,\qquad Y_T=Z_T\circ\lambda_T.
\]
Since $b_k\downarrow0$, the map $\lambda_T$ is an increasing
homeomorphism of $[0,1]$. It preserves the trace, its order and every
variation seminorm.

\FigOne

\subsection{Main results}
For a continuous path $f$ on $[0,1]$ and $r\ge1$ write
\[
 V_r(f)=\sup_{0=s_0<\cdots<s_l=1}
   \left(\sum_{j=1}^l|f(s_j)-f(s_{j-1})|^r\right)^{1/r}.
\]
For a finite sequence we use the same notation with increasing
subsequences of indices. Let $\V_r$ be the closure of the polygonal paths
starting at zero under the norm $V_r$. This separable Banach space embeds
continuously into $C([0,1],\C)$. We use the sum metric on products.
For random elements $A,B$ in a metric space $(E,d)$ write
\[
 \W_j(A,B)=\inf\bigl(\E d(A',B')^j\bigr)^{1/j},\qquad j=1,2,
\]
where the infimum is over all couplings of their laws.

\begin{theorem}\label{thm:1.1}
For each fixed $r>2$ the random paths $Y_T,Y$ take values in $\V_r$ and
\begin{equation}\label{eq:1.7}
 \W_2\bigl((U_T,Y_T),(U,Y)\bigr)\ll_r(\log T\log\log T)^{-1/2}
 \quad\text{on }[1,2]\times\V_r .
\end{equation}
In particular $Y_T\Longrightarrow Y$ in the uniform topology.
\end{theorem}

Proposition~\ref{thm:4.3} gives a complementary lower bound in the
variation norm. The full complex phase in \eqref{eq:1.4} is essential for
Theorem~\ref{thm:1.1}. Taking the supremum of the modulus removes it.
We recover the maximum law of \cite[Appendix~A]{DZZ} with error estimates
for the moments and the distribution function.

\begin{corollary}\label{thm:1.2}
Let
\[
 M_T=\frac1{\sqrt T}\max_{0\le x\le T}|S_x(t)|,\qquad
 M_\infty=\sqrt{\frac U{2\pi}}\,H,\qquad
 H=\sup_{\substack{k\ge1\\v\in\R}}
   \left|\sum_{m>k}\frac{X(m)}m+\frac{X(k)}k B(v)\right|.
\]
Then
\[
 \W_2(M_T,M_\infty)+
 \sum_{j=1}^2\big|\E M_T^j-\E M_\infty^j\big|
 \ll(\log T\log\log T)^{-1/2}
\]
and
\[
 \sup_{x\in\R}\big|\Prob(M_T\le x)-\Prob(M_\infty\le x)\big|
 \ll(\log T\log\log T)^{-1/2}.
\]
\end{corollary}

\begin{proof}[Proof of the Wasserstein and moment estimates]
The modulus on a straight segment attains its maximum at an endpoint.
Since $\lambda_T$ is onto, $M_T=\|Y_T\|_\infty$ and
$M_\infty=\|Y\|_\infty$. The supremum norm is $1$-Lipschitz on $\V_3$.
Apply Theorem~\ref{thm:1.1} with $r=3$ and use Cauchy--Schwarz in a
coupling for the second moments. Both suprema have bounded second
moments by Lemma~\ref{thm:2.1} and \eqref{eq:2.7}.

The endpoints of the arc with $k=1$ differ by one after division by $D$,
so $H\ge1/2$. Since $U$ is independent of $H$, the conditional density
of $M_\infty$ given $H$ is
\[
 \frac{4\pi x}{H^2}\,\mathbf{1}_{[H/\sqrt{2\pi},\,H/\sqrt\pi]}(x)
 \le 8\sqrt\pi .
\]
In Section~\ref{sec:dist} we use this density bound together with
a fourth moment estimate near the threshold to prove the assertion
about distribution functions.
\end{proof}

At $r=2$ the choice of partition matters even for the order of magnitude.
The partition into all $T$ steps gives squared increments summing to one.
The optimal partition gives logarithmic growth. For comparison, the
sharp $L^2$ estimate for square variation of the trigonometric system
involves a logarithmic weight on the squared Fourier coefficients
\cite{LL}. For the logarithmic phase in \eqref{eq:1.1}, the leading
constant is determined by the largest squared chord length per unit
angle on the unit circle.

\begin{theorem}\label{thm:1.3}
Let $c_*=\max_{z>0}4\sin^2(z/2)/z$. Then
\begin{equation}\label{eq:1.8}
 \E\left|V_2(Z_T)^2-\frac{c_*U_T}{24}\log T\right|\ll 1 .
\end{equation}
There is an absolute constant $C$ such that, for every sufficiently
large $T$ and all $t\in[T,2T]$,
\[
 V_2(Z_T)^2\ge\frac{c_*U_T}{24}\log T-C .
\]
With deterministic centering we have
\[
 \E V_2(Z_T)^2=\frac{c_*}{16}\log T+O(1),\qquad
 \E\left|V_2(Z_T)^2-\frac{c_*}{16}\log T\right|
     =\frac{c_*}{96}\log T+O(1).
\]
Almost surely $Y$ has infinite $2$-variation on each $I_k$. For every
fixed $1\le r<2$ one has $\E V_r(Z_T)^r\asymp_r T^{1-r/2}$,
with the limiting profile given in Proposition~\ref{thm:5.1}.
\end{theorem}

The random height accounts for the fluctuations of order $\log T$.
Indeed, $U_T$ has the same law as $U$, so \eqref{eq:1.8} gives
\[
 \W_1\left(\frac{V_2(Z_T)^2}{\log T},\frac{c_*U}{24}\right)
 \ll\frac1{\log T}.
\]
The limiting law is uniform on $[c_*/24,c_*/12]$.

To describe the original time scale, define a right-continuous process by
\begin{equation}\label{eq:1.9}
 Z(0)=0,\qquad Z(u)=D\sum_{m\ge U/(2\pi u)}\frac{X(m)}m
 \quad(0<u\le 1).
\end{equation}
It has jumps of size $DX(k)/k$ at $U/(2\pi k)$. We consider the two
clocks jointly, using the same $U,W,X$ in all limiting coordinates.

\begin{theorem}\label{thm:1.4}
Fix $r>2$, $1\le p<\infty$ and an integer $d\ge0$.
Uniformly over deterministic $u_1,\ldots,u_d\in[0,1]$, which may depend on
$T$, we have on $[1,2]\times\V_r\times L^p([0,1],\C)\times\C^d$
\[
 \begin{aligned}
 &\W_2\Bigl((U_T,Y_T,Z_T,(Z_T(u_j))_{j\le d}),
             (U,Y,Z,(Z(u_j))_{j\le d})\Bigr)\\
 &\hspace{37mm}\ll_{r,p,d}(\log T\log\log T)^{-1/2}.
 \end{aligned}
\]
The same observation points are used in both vectors.
If $\rho_T\colon[0,1]\to[0,1]$ are increasing homeomorphisms
independent of $t$, then the laws of $Z_T\circ\rho_T$ have no tight
subsequence in $C([0,1],\C)$.
\end{theorem}

The uniformity in the observation points does not extend to arbitrary
times chosen as functions of the height. Section~\ref{sec:6} gives an
example at the first stationary point. Proposition~\ref{thm:6.1}
gives a continuous parametrization of the graph and extends the joint
Wasserstein estimate to this extra coordinate in $r$-variation.
At every jump the time coordinate pauses while the complex coordinate
traverses the full arc. This is related to the use of decorated paths
in other functional limit theorems, for instance \cite{FFMT}.
Section~\ref{sec:7} uses Harper's low-moment theorem \cite{Harper}
to characterize the lengths $M$ for which the shorter paths normalized
by $\sqrt M$ tend to zero in probability. For $r>2$ the criterion
in both the uniform and $r$-variation norms is $\min(M,T/M)\to\infty$.
In this range the $r$-variation tends to zero in every positive
moment of order less than two. The second moment can stay bounded
away from zero.

\subsection{Outline of the proof}
Theorems~\ref{thm:1.1} and~\ref{thm:1.4} use the same coupling.
We keep $N$ arcs and control the omitted part in mean square by a
variational Fourier estimate. A stationary phase expansion compares the
retained arcs with a finite curve built from the phases $p^{-it}$ and
one additional phase. To replace these phases by independent circle
variables we smooth different primes at different angular resolutions.
The resulting frequency count permits Fourier comparison, while the
mean square smoothing error is summable against the weights $1/n^2$.

The distribution function of the maximum requires a more local
estimate. After smoothing the prime phases, we group the heights
into short intervals. For fixed smoothed phases, only a small fraction
of these intervals can place the maximum near the threshold.
A fourth moment estimate for the perturbation retains this fraction
even after taking a maximum over partial sums.

For the critical variation we write $H_k=t/(2\pi k)^2$.
On each side of $a_k$, the range $C\sqrt{H_k}\le |n-a_k|\le cH_k$
supplies the logarithmic term. We approximate the contribution of each
block of a partition by a squared chord and sum the errors with their
dependence on $|n-a_k|$ intact. This gives an error $O(H_k)$ uniformly
for $k\le\lfloor\log T\rfloor$. A separate estimate using $3$-variation
controls increments crossing the cuts between stationary points.
Together these estimates yield the bounded remainder in \eqref{eq:1.8}.

\section{Variation estimates and the random series}\label{sec:2}

We record two facts about the spaces used above. The space of continuous
paths starting at zero with finite $V_r$ is complete in that norm. Indeed,
a Cauchy sequence converges uniformly, and the bound for its differences
passes to the limit on each finite partition. Polygonal paths with rational
breakpoints and vertices in $\mathbb Q+i\mathbb Q$ are dense in the
polygonal closure, by approximation of their piecewise constant
derivatives in $L^1$. Moreover, for $1\le q<r$,
\begin{equation}\label{eq:2.1}
 V_r(f)\le (2\|f\|_\infty)^{1-q/r}V_q(f)^{q/r}.
\end{equation}
This follows by factoring $|\Delta f|^{r-q}$ out of each summand.

The variation of a polygonal path equals the variation of its vertex
sequence. To see this, take any partition and round its points on each
segment to the two endpoints, using a single uniform threshold on the
fractional coordinates. The rounded times are ordered and the expected
value of the path at each rounded time is the original interpolated
value. Jensen's inequality gives the assertion. In particular, if
$\Pi f$ is the polygonal interpolant of $f$ on a mesh, then
$V_q(\Pi f)\le V_q(f)$. As the mesh size tends to zero,
$\|\Pi f-f\|_\infty\to0$ by uniform continuity, while
$V_q(\Pi f-f)\le 2V_q(f)$. Applying \eqref{eq:2.1} to $\Pi f-f$ shows
that any continuous path starting at zero with finite $q$-variation
for some $q<r$ belongs to $\V_r$. Approximation on deterministic meshes
also gives measurability in $\V_r$ whenever the point evaluations are
measurable.

\subsection{A Fourier estimate for ordered sums}

The localization below is the device used for the maximum in
\cite[\S2]{DZZ}. For variation we use the real-line variational
Carleson theorem of Oberlin, Seeger, Tao, Thiele and Wright
\cite[Theorem~1.2]{OSTTW}. The exponent of integration can be any
$r/(r-1)<a<\infty$ when $r>2$.

\begin{lemma}\label{thm:2.1}
Let $r>2$, let $H$ be an integer with $1\le H\le T$, and set
$P_j(t)=\sum_{n\le j}c_n n^{it}$ with arbitrary complex coefficients
and $P_0=0$. For $r/(r-1)<a<\infty$ there is a fixed Schwartz function
$\Phi$ such that
\begin{equation}\label{eq:2.2}
 \frac1T\int_T^{2T} V_r\big((P_j(t))_{j=0}^H\big)^a\,\mathrm dt
 \ll_{a,r}\frac1T\int_{\R}|\Phi(t/T)P_H(t)|^a\,\mathrm dt.
\end{equation}
In particular,
\begin{equation}\label{eq:2.3}
 \E V_r\big((P_j(t))_{j=0}^H\big)^2\ll_r\sum_{n\le H}|c_n|^2.
\end{equation}
Estimate \eqref{eq:2.3} holds with $n^{-it}$ as well, and with $X(n)$
for all finite $H$.
\end{lemma}

\begin{proof}
Take $\phi\in C_c^\infty((-1/10,1/10))$ with $\phi\ge0$ and $\int\phi=1$.
Put $\Phi(y)=\int\phi(v)e^{ivy}\,\mathrm dv$.
Then $|\Phi(y)|\ge\cos(1/5)$ on $[1,2]$. In angular frequency the
summands of $\Phi(t/T)P_H(t)$ have supports in the intervals of radius
$1/(10T)$ about $\log n$. Consecutive centers are separated by at
least $1/H$. Thus increasing the upper limit of Fourier integration
through successive gaps recovers all the functions $\Phi(t/T)P_j(t)$
in order. The variation along these selected cutoffs is bounded by
the full variation in the integration limit. This proves \eqref{eq:2.2}
by the variational Carleson theorem. Since $2>r/(r-1)$, we may take
$a=2$. Plancherel and disjointness give
\[
 T^{-1}\int_{\R}|\Phi(t/T)P_H(t)|^2\,\mathrm dt
 =\|\Phi\|_{L^2(\R)}^2\sum_{n\le H}|c_n|^2,
\]
so the constant in \eqref{eq:2.3} is independent of $H$ and $T$.
Complex conjugation gives the negative sign.

For fixed $H$, the prime phases $(p^{-it})_{p\le H}$ tend in
distribution to independent uniform circle variables as $T\to\infty$.
Indeed every nonconstant character has average tending to zero by
unique factorization and integration of an exponential. The square of
the finite variation norm is a bounded continuous function on this
finite torus, so \eqref{eq:2.3} passes to the random model.
\end{proof}

\subsection{Concatenation of arcs}

For $v\ge1$, integration by parts yields
\begin{equation}\label{eq:2.4}
 B(-v)=1-B(v)=
 \frac{e^{-i\pi/4}e^{-iv^2/2}}{\sqrt{2\pi}\,v}+O(v^{-3}).
\end{equation}
The first equality follows by symmetry and the full Fresnel integral.
For the expansion, integrate the tail twice using
$(e^{-iy^2/2})'=-iy e^{-iy^2/2}$.

\begin{lemma}\label{thm:2.2}
The function $F$ is $1/3$-H\"older on $[0,1]$. It has finite
$r$-variation exactly when $r>2$.
\end{lemma}

\begin{proof}
By \eqref{eq:2.4}, $|F(s)|\ll s$ near zero and $|1-F(s)|\ll1-s$
near one. On $[\eta,1-\eta]$ we have $|F'|\ll\eta^{-2}$. Clipping
two arguments to that interval costs $O(\eta)$, after which the
derivative bound gives $O(|s-s'|\eta^{-2})$. Take
$\eta=|s-s'|^{1/3}$ for small differences.

Variation is unchanged under increasing reparametrization. For a
partition of $[1,\infty]$, group increments of $B$ by their left
endpoints in $[M,2M)$ for dyadic $M$. Each is $O(1/M)$ by
\eqref{eq:2.4}. Their absolute lengths sum to $O(M)$ by the bounded
derivative on $[M,2M]$ and the single possible crossing of $2M$.
The $r$th powers therefore sum to $O_r(M^{2-r})$. For $r>2$ we can
sum over $M$ and use symmetry and smoothness on $[-1,1]$.
Conversely, at $v_j=\sqrt{2\pi j}$ the leading terms in
\eqref{eq:2.4} alternate in sign, whence
$|B(v_{j+1})-B(v_j)|\gg j^{-1/2}$ for large $j$.
These squared increments have divergent sum.
\end{proof}

For $c=(c_1,\ldots,c_N)$ put $\A_N(c)=0$ on $[0,q_{N+1}]$ and define
\begin{equation}\label{eq:2.5}
 \A_N(c)(s)=\sum_{k<m\le N}c_m+c_k F(r_k(s))
 \qquad(s\in I_k,\ k\le N).
\end{equation}
Let $P_j(c)=\sum_{n\le j}c_n$. For each $r>2$ we have
\begin{equation}\label{eq:2.6}
 V_r(\A_N(c))\ll_r V_r\big((P_j(c))_{j=0}^N\big).
\end{equation}
Indeed, split any increment crossing block boundaries at the first
and last such boundaries. The middle pieces are disjoint increments
of the sequence of tail sums in decreasing index order, whose variation equals that of
the prefixes. The remaining pieces are disjoint within individual arcs
and contribute at most $V_r(F)^r\sum_k|c_k|^r$ to the sum of their
$r$th powers. The latter coefficient sum is bounded by the $r$th power
of the prefix variation. The triangle inequality in $\ell^r$ proves
\eqref{eq:2.6}.

With $c_m=X(m)/m$, the finite curves $\A_N(c)$ are Cauchy in
$L^2(\Prob;\V_r)$ by \eqref{eq:2.3} and \eqref{eq:2.6}, extending
each coefficient vector by zeros. The series $\sum_m X(m)/m$
converges almost surely as well. The $L^2$ norm of the largest
prefix in modulus within the block $2^j<m\le 2^{j+1}$ is
$O(2^{-j/2})$ by Lemma~\ref{thm:2.1} with $r=3$. These norms are
summable, so the sum of the block maxima is finite almost surely.
Hence the limit agrees with \eqref{eq:1.4} after multiplication by
$D$. In particular,
\begin{equation}\label{eq:2.7}
 \E V_r\big(Y-D\A_N((X(m)/m)_{m\le N})\big)^2\ll_r N^{-1}.
\end{equation}

For the step process, almost surely
\[
 \sup_{j\ge N}\left|\sum_{m>j}\frac{X(m)}m\right|
 \le 2\sup_{h\ge N}\left|\sum_{N<m\le h}\frac{X(m)}m\right|.
\]
The right-hand side has second moment $O(1/N)$ by \eqref{eq:2.3}
for finite upper cutoffs, followed by monotone convergence. It tends
to zero almost surely by the convergence of the series proved above.
Thus the finite step processes converge uniformly almost surely,
which gives right continuity and existence of left limits for
\eqref{eq:1.9}. For $p<\infty$ the finite step processes depend
continuously on the height in $L^p$, and their values at fixed times
are Borel functions of the input. This gives measurability of both
kinds of limiting coordinates. Lemma~\ref{thm:2.2} also gives the
infinite $2$-variation assertion of Theorem~\ref{thm:1.3}, since
$DX(k)/k$ is nonzero for every $k$.

\section{Approximating the finite path}\label{sec:3}

We need the order of the contributions before the maximum is taken.
Put
\begin{equation}\label{eq:3.1}
 d(t)=\sqrt{t/(2\pi)},\qquad
 \theta(t)=t\log(t/(2\pi))-t-\pi/4,\qquad
 D_T=e^{i\theta(t)}\sqrt{U_T/(2\pi)}.
\end{equation}
We isolate the contribution of each stationary point in the window
$|w_k(x)|\le A$, where $A=T^{1/20}$ throughout this section.
We adapt the calculation in \cite[\S2]{DZZ}.

\begin{lemma}\label{thm:3.1}
For integers $1\le N\le(\log T)^3$, $1\le k\le N$ and real
$b_k\le x\le b_{k-1}$, $T\le t\le 2T$, one has uniformly
\begin{equation}\label{eq:3.2}
 \frac{\widetilde S_x(t)-\widetilde S_{b_N}(t)}{\sqrt T}
 =D_T\left(\sum_{k<m\le N}\frac{m^{-it}}m
       +\frac{k^{-it}}k B(w_k(x))\right)+O(N/A).
\end{equation}
\end{lemma}

\begin{proof}
For $k\ge1$, $w_k(b_k)=-\sqrt t/(2k+1)$. At the other endpoint the
value is $\sqrt t/(2k-1)$ for $k\ge2$ and $(2\pi T-t)/\sqrt t$ for
$k=1$. Thus each window $|w_k|\le A$ lies inside its own block.
If $w=w_k(n)$ in this window, then $n=a_k(1+w/\sqrt t)$ and
\[
 t\log n-2\pi kn
 =\theta(t)+\pi/4-t\log k-w^2/2+O(A^3/\sqrt T).
\]
The term $2\pi kn$ does not affect the exponential at integer $n$.
Consecutive values of $w$ are spaced by $2\pi k/\sqrt t$. The
integrand $e^{-iw^2/2}$ has total variation $O(A^2)$ on $[-A,A]$.
The difference between its sum and its integral divided by the mesh
size is $O(1+A^2)$, including the endpoints. As there are
$O(1+A\sqrt T/k)$ terms, uniformly for $|v|\le A$ this gives
\[
 \frac{e^{-i\theta(t)}}{d(t)}\sum_{-A<w_k(n)\le v} n^{it}
 =\frac{k^{-it}}k\{B(v)-B(-A)\}+O(A^4/\sqrt T).
\]

On either remaining portion of $[b_k,b_{k-1}]$ the derivative
$t/(2\pi x)$ of the phase in cycles is monotone and at distance
$\gg A/\sqrt T$ from every integer. This follows from the values
$k/(1\pm A/\sqrt t)$ at the window boundaries and the half-integer
block boundaries, with $t/(2\pi T)\in[1/(2\pi),1/\pi]$ at the last
endpoint. The Kusmin--Landau inequality \cite[Theorem~2.1]{GK}
bounds every partial sum there by $O(\sqrt T/A)$. For this use one
may also telescope the exponentials by writing, for $f(x)=t\log x$,
\[
 e^{if(n)}=\frac{e^{if(n+1)}-e^{if(n)}}{e^{i(f(n+1)-f(n))}-1}.
\]
The reciprocal factor has size and total variation $O(\sqrt T/A)$
along a monotone interval of phase differences separated from
$2\pi\mathbb Z$ as above, and one endpoint can be discarded.

By \eqref{eq:2.4}, replacing a completed window by its full
contribution costs $O(1/(kA))$ in normalized units. The same bound
applies to the Fresnel tail when $x$ is outside the window in its
block. Since $A^4/\sqrt T\le 1/A$, summing in descending order of
index and allowing $2/\sqrt T$ for linear interpolation proves
\eqref{eq:3.2}.
\end{proof}

\subsection{Continuous and step approximations}

For $a\in[1,2]$ and coefficients $c$ define
\begin{equation}\label{eq:3.3}
 \mathcal S_N(a,c)(u)=
 \sum_{m\le N}c_m\mathbf 1_{\{u\ge a/(2\pi m)\}}.
\end{equation}
For $\omega\in\Torus$ and a vector $z$ of prime phases up to $N$,
write $z(m)=\prod_{\ell\mid m}z(\ell)^{\nu_\ell(m)}$, where
$\nu_\ell(m)$ is the exponent of the prime $\ell$ in $m$.
The empty product is one. For fixed $p,r,d$ as in
Theorem~\ref{thm:1.4} and any deterministic
$\mathbf u=(u_1,\ldots,u_d)\in[0,1]^d$, introduce the finite model
\begin{equation}\label{eq:3.4}
 \begin{gathered}
 c_m=\sqrt{a/(2\pi)}\,\omega z(m)/m,\qquad 1\le m\le N,\\
 \G_N(a,\omega,z)=
 \big(a,\A_N(c),\mathcal S_N(a,c),
           (\mathcal S_N(a,c)(u_j))_{j\le d}\big).
 \end{gathered}
\end{equation}
We denote the product space in Theorem~\ref{thm:1.4} by $E$, its
sum norm on differences by $\|\cdot\|_E$, and the two full random
vectors in that theorem by $G_T$, $G$. We suppress their dependence
on $\mathbf u$, using the same points for both vectors even when
$\mathbf u$ varies with $T$. Use the phase vectors
\[
 \xi_T=(U_T,e^{i\theta(t)},(\ell^{-it})_{\ell\le N}),\qquad
 \xi=(U,W,(X(\ell))_{\ell\le N}),
\]
where $\ell$ denotes a prime.

\begin{proposition}\label{thm:3.2}
Uniformly for $1\le N\le(\log T)^3$ and $\mathbf u\in[0,1]^d$,
\[
 \big(\E\|G_T-\G_N(\xi_T)\|_E^2\big)^{1/2}
 +\big(\E\|G-\G_N(\xi)\|_E^2\big)^{1/2}
 \ll_{r,p,d} N^{-1/2}.
\]
\end{proposition}

\begin{proof}
For the limiting variables use \eqref{eq:2.7} and the maximal tail
bound following it. On the arithmetic side let
\[
 Z_T^{(>b_N)}(u)=
 \frac{\widetilde S_{Tu}(t)-\widetilde S_{\min(Tu,b_N)}(t)}{\sqrt T},
 \qquad Y_T^{(>b_N)}=Z_T^{(>b_N)}\circ\lambda_T.
\]
The removed initial portion stops at $b_N\le T/(\pi(N+1/2))$.
Its variation is bounded by the variation up to the ceiling of this
deterministic bound. By Lemma~\ref{thm:2.1}, for each fixed $q>2$
we have
\begin{equation}\label{eq:3.5}
 \E V_q\big(Z_T-Z_T^{(>b_N)}\big)^2
 =\E V_q\big(Y_T-Y_T^{(>b_N)}\big)^2\ll_q 1/N.
\end{equation}
This controls all the required norms for the discarded part since
the paths start at zero.

Take $c$ from \eqref{eq:3.4} with input $\xi_T$. For $s\in I_k$,
$k\le N$, the definition \eqref{eq:1.6} and the boundary values in
Lemma~\ref{thm:3.1} imply
\[
 |h(w_k(x_t(s)))-r_k(s)|\ll k/\sqrt T.
\]
The H\"older bound of Lemma~\ref{thm:2.2} and \eqref{eq:3.2} now give
\[
 \big\|Y_T^{(>b_N)}-\A_N(c)\big\|_\infty
 \ll\frac NA+\max_{k\le N}\frac1k
           \left(\frac{k}{\sqrt T}\right)^{1/3}
 \ll \frac NA+T^{-1/6}.
\]
Both curves vanish on $[0,q_{N+1}]$. Choose $2<q<r$.
Lemma~\ref{thm:2.1}, \eqref{eq:3.5} and \eqref{eq:2.6} bound
the $L^2$ norms of their $q$-variations by $O_q(1)$, since the
common factor $D_T$ is bounded. For $f=Y_T^{(>b_N)}-\A_N(c)$,
\eqref{eq:2.1} and monotonicity of probability norms yield
\[
 \|V_r(f)\|_{L^2}
 \le\left(2\sup_{T\le t\le 2T}\|f\|_\infty\right)^{1-q/r}
       \|V_q(f)\|_{L^2}^{q/r}
 \ll_{q,r}(N/A+T^{-1/6})^{1-q/r}.
\]
This is $o(N^{-1/2})$ uniformly for $N\le(\log T)^3$ since $q<r$
is fixed.

For the original clock, outside the windows $|w_k(Tu)|\le A$,
$k\le N$, the step approximation $\mathcal S_N(U_T,c)$ differs
from $Z_T^{(>b_N)}$ by $O(N/A)$ by \eqref{eq:2.4} and
\eqref{eq:3.2}. Inside, the difference is $O(1)$, and the total
window length is $O(A\log(2N)/\sqrt T)$. Thus for each fixed $p$,
\[
 \|Z_T^{(>b_N)}-\mathcal S_N(U_T,c)\|_{L^p}
 \ll_p \frac NA+\left(\frac{A\log(2N)}{\sqrt T}\right)^{1/p}
 =o(N^{-1/2})
\]
uniformly for $N\le(\log T)^3$. At a deterministic $u_j$ each
window can occur only if $|t-2\pi kTu_j|\le A\sqrt{2T}$, so their
union has probability $O(NA/\sqrt T)$ uniformly in $u_j$.
Consequently the $L^2$ norm in the height variable of the error at
$u_j$ is $O(N/A+(NA/\sqrt T)^{1/2})=o(N^{-1/2})$.
This last step is necessary because evaluation at a point is not
continuous for the $L^p$ norm, even on continuous functions.
\end{proof}

\section{Quantitative comparison of the phases}\label{sec:4}

Here the number of retained arcs and the number of primes whose phases
must be approximated have different scales. Fix a small absolute constant
$c_0>0$, to be chosen below, and set
\[
 K=\lfloor c_0\log T\rfloor,\qquad N=K^2,\qquad
 J=\lceil N^\kappa\rceil,\qquad \kappa\ge p+2.
\]
Here $\kappa$ is a fixed exponent. We can take $\kappa=p+2$ for the path laws
and will use a finer partition in Section~\ref{sec:6}. The parameters
$p,r,d,\kappa$ are fixed before $T\to\infty$. In particular $N\le(\log T)^3$
and $J$ grows only as a fixed power of $\log T$. We will show that, uniformly in the
observation points,
\begin{equation}\label{eq:4.1}
 \W_2\big(\G_N(\xi_T),\G_N(\xi)\big)
 \ll_{r,p,d}(K\log K)^{-1/2}.
\end{equation}

\subsection{Angular smoothing}

On $[-\pi,\pi]$ with normalized Lebesgue measure define, for positive
integers $H$,
\[
 L_H(x)=\frac1H\left|\sum_{j=0}^{H-1}e^{ijx}\right|^2,\qquad
 J_H(x)=\frac{L_H(x)^3}{\displaystyle
           \int_{-\pi}^{\pi}L_H(y)^3\,\mathrm{d}y/(2\pi)}.
\]
The even probability density $J_H$ has Fourier degree $3(H-1)$.
For an angle $\eta$ with this density we have
\begin{equation}\label{eq:4.2}
 \E\eta=0,\qquad \E\eta^2\ll H^{-2},\qquad
 \E\eta^4\ll H^{-4}.
\end{equation}
Indeed, $L_H(x)\ll\min(H,(Hx^2)^{-1})$ and $L_H(x)\asymp H$ for
$|x|\le1/H$. The denominator is therefore comparable to $H^2$.
Integrating $J_H(x)\ll\min(H,H^{-5}|x|^{-6})$ on either side of
$|x|=1/H$ gives the two moment bounds. The fourth moment will be
used in Section~\ref{sec:dist}.

Take independent angles $\eta_0,\eta_\ell$ with respective densities
$J_{H_0},J_{H_\ell}$, independent also of the input, where
\begin{equation}\label{eq:4.3}
 H_0=K,\qquad
 H_\ell=\max\{1,\lfloor(K/\ell)^{2/3}\rfloor\}
 \qquad(\ell\le N,\ \ell\text{ prime}).
\end{equation}
A superscript $\circ$ on either input denotes multiplication of its
common phase by $e^{i\eta_0}$ and of each prime phase by
$e^{i\eta_\ell}$, leaving the height unchanged. Every prime larger
than $K$ thus acquires a completely uniform phase.

\begin{lemma}\label{thm:4.1}
For $\zeta_0$ equal to either $\xi_T$ or $\xi$ we have
\[
 \E\|\G_N(\zeta_0^\circ)-\G_N(\zeta_0)\|_E^2
 \ll_{r,d}(K\log K)^{-1}.
\]
\end{lemma}

\begin{proof}
Condition on all the perturbing angles. Apart from the bounded common
scalar, the coefficients of the difference are $\Delta_m m^{-it}$ or
$\Delta_m X(m)$, where
\[
 \Delta_m=\frac{\exp\big(i\eta_0+i\sum_{\ell\mid m}
                      \nu_\ell(m)\eta_\ell\big)-1}{m}.
\]
Write $P_j=\sum_{m\le j}\Delta_m z(m)$ with $z(m)=m^{-it}$ or $X(m)$ as
appropriate. Each step-function difference, including its evaluations,
is bounded in modulus by $2\max_j|P_j|$ times the common factor in
modulus. This holds pointwise, even though the step locations depend
on the height. By \eqref{eq:2.6} and $P_0=0$ we have
\[
 \|\G_N(\zeta_0^\circ)-\G_N(\zeta_0)\|_E
 \ll_{r,d}V_r\big((P_j)_{j=0}^N\big).
\]
Here the bounded common factor has already been removed. Given the
angles, the $\Delta_m$ are fixed and the averaging variable $t$ still
ranges over the full interval $[T,2T]$ in the arithmetic case.
In particular no conditioning on a height bin occurs at this step.
Lemma~\ref{thm:2.1} now gives the conditional second moment bound
$O_{r,d}(\sum_{m\le N}|\Delta_m|^2)$.

By independence, centering, \eqref{eq:4.2} and $|e^{ix}-1|\le|x|$,
\[
 \E\sum_{m\le N}|\Delta_m|^2
 \ll K^{-2}+\sum_{\ell\le N}H_\ell^{-2}
                  \sum_{m\ge1}\frac{\nu_\ell(m)^2}{m^2}.
\]
Indeed the angles are centered as real random variables on
$[-\pi,\pi]$, so all mixed terms in the expected square of the angle
vanish. Since $\nu_\ell(m)^2=\sum_{j\ge1}(2j-1)\mathbf 1_{\ell^j\mid m}$,
the inner sum equals $\zeta(2)\sum_{j\ge1}(2j-1)\ell^{-2j}\ll\ell^{-2}$.
Using $H_\ell\ge(K/\ell)^{2/3}/2$ for $\ell\le K$ gives
\[
 \E\sum_{m\le N}|\Delta_m|^2
 \ll K^{-2}+K^{-4/3}\sum_{\ell\le K}\ell^{-2/3}
       +\sum_{\ell>K}\ell^{-2}
 \ll (K\log K)^{-1}.
\]
The last estimates follow by partial summation from the Chebyshev
bound $\pi(y)\ll y/\log y$.
\end{proof}

\subsection{Discretizing the height}

Let $a^\flat$ be the midpoint of the interval containing $a$ in a
partition of $[1,2]$ into $J$ equal intervals, with ties settled
consistently. Write $\zeta_0^{\circ,\flat}$ for the smoothed vector
with height so replaced. For either input,
\begin{equation}\label{eq:4.4}
 \big(\E\|\G_N(\zeta_0^{\circ,\flat})
              -\G_N(\zeta_0^\circ)\|_E^2\big)^{1/2}
 \ll_{r,p,d}\frac{\log(2N)}J+J^{-1/p}
                 +\frac{\log(2N)}{\sqrt J}.
\end{equation}
Indeed, all output norms are deterministically $O_{r,d}(\log(2N))$
by the triangle inequality applied to the individual arcs. Changing the
factor $\sqrt a$ costs $O_{r,d}(J^{-1}\log(2N))$. Moving the step at
$a/(2\pi m)$ costs at most $O(m^{-1}(mJ)^{-1/p})$ in $L^p$, which
sums to the second term. At a deterministic $u$, the $m$th indicator
can change only if $|a-2\pi mu|\le1/J$. Thus the cost of these changes
in the $L^2$ norm over the probability space is at most
\[
 C\sum_{m\le N}\frac1m
       \Prob\big(|a-2\pi mu|\le 1/J\big)^{1/2}
 \ll\frac{\log(2N)}{\sqrt J}
\]
by the triangle inequality and uniformity of $a$. The probability is
at most $2/J$ for every $u\in[0,1]$, including $u=0$. This bound
uses no independence of the height and phase. The first coordinate
costs at most $1/J$.

\subsection{Fourier comparison on each interval}

The joint law of the smoothed angular coordinates of $\xi$ is Haar
measure conditional on each height bin. The following argument
controls the corresponding density for $\xi_T$.

\begin{lemma}\label{thm:4.2}
For $c_0$ small enough and $T$ sufficiently large,
\[
 d_{\mathrm{TV}}\big(\mathcal L(\xi_T^{\circ,\flat}),
                       \mathcal L(\xi^{\circ,\flat})\big)
 \ll T^{-1/2},
\]
where $d_{\mathrm{TV}}$ is total variation distance between probability
laws.
\end{lemma}

\begin{proof}
Each bin has mass $1/J$ in both laws. Conditional on a bin, $t$ is
uniform on an interval $I\subset[T,2T]$ of length $T/J$. Convolution
with the product of the angular kernels gives a trigonometric
polynomial density relative to normalized Haar measure. Only
frequencies $(h_0,(h_\ell))$ with $|h_j|\le3(H_j-1)$ occur.
By partial summation,
\begin{equation}\label{eq:4.5}
 \sum_{\ell\le K}H_\ell\log\ell
 \le K^{2/3}\sum_{\ell\le K}\frac{\log\ell}{\ell^{2/3}}\ll K.
\end{equation}
Counting also the common phase, the number of frequencies is at most
\[
 (6K-5)\prod_{\ell\le K}(6H_\ell-5)\le e^{CK}
\]
for an absolute $C$, since $\log(6H_\ell)\ll H_\ell\log\ell$ and
each prime $\ell>K$ contributes exactly one frequency, zero. In
particular the cutoff $N=K^2$ does not enter this exponential bound.

Up to complex conjugation and a multiplier of modulus at most one,
a nonconstant Fourier coefficient is
\begin{equation}\label{eq:4.6}
 \frac JT\int_I\exp\big(ih_0\theta(t)-it\Lambda\big)\,\mathrm dt,
 \qquad \Lambda=\sum_{\ell\le K}h_\ell\log\ell.
\end{equation}
If $h_0=0$, then $e^\Lambda=a/b$ for distinct positive integers
$a,b\le e^{CK}$ by \eqref{eq:4.5} and unique factorization. Hence
$|\Lambda|\ge e^{-CK}$, on increasing $C$ if needed. The coefficient
is $O(Je^{CK}/T)$. If $h_0\ne0$, the derivative of the phase is
$h_0\log(t/(2\pi))-\Lambda$. Since $|\Lambda|\le CK$, choosing
$c_0$ small ensures that this monotone derivative has modulus
$\gg |h_0|\log T$ throughout. Integration by parts gives
$O(J/(T\log T))$.

The $L^1$ distance of the conditional density from one is at most the
sum of the absolute nonconstant coefficients, hence $O(Je^{C'K}/T)$
with $C'$ absolute. Choose $c_0$ with $\max(C,C')c_0<1/4$ and $C$
large enough to include the bound for $|\Lambda|$. For every fixed
$\kappa$, we have $J\le T^{1/4}$ for all sufficiently large $T$. This
proves the stated estimate uniformly in the bin. Since the binned heights have identical distributions,
the total variation of the joint laws is the average of the conditional
distances, with no further factor of $J$.
\end{proof}

\begin{proof}[Proof of the rates in Theorems~\ref{thm:1.1} and \ref{thm:1.4}]
Couple the binned, smoothed inputs by their common mass. By
Lemma~\ref{thm:4.2} they disagree with probability $O(T^{-1/2})$.
The diameter of the image of $\G_N$ is $O_{r,d}(\log(2N))$, so the
corresponding Wasserstein cost is $O_{r,d}(T^{-1/4}\log(2N))$.
Combining \eqref{eq:4.4} and Lemma~\ref{thm:4.1} on both sides by
the triangle inequality proves \eqref{eq:4.1}. Including
Proposition~\ref{thm:3.2}, we obtain the full bound
\[
 \W_2(G_T,G)\ll_{r,p,d}
 N^{-1/2}+(K\log K)^{-1/2}+J^{-1/p}
 +\frac{\log(2N)}{\sqrt J}+T^{-1/4}\log(2N).
\]
Since $N=K^2$ and $J\ge N^{p+2}$, all terms except the second are
$O_{r,p,d}(K^{-1})$ for large $T$. Substituting
$K=\lfloor c_0\log T\rfloor$ proves the assertion uniformly in
$\mathbf u\in[0,1]^d$. Projection onto the first two coordinates,
for instance with $p=1$ and no evaluation points, gives
\eqref{eq:1.7}.
\end{proof}

\subsection{A lower bound from the prime increments}

The dependence on $T$ in Theorem~\ref{thm:1.1} cannot be replaced by a
negative power of $T$. The following lower bound leaves a gap in the
exponent of $\log T$ for fixed $r>2$.

\begin{proposition}\label{thm:4.3}
For every fixed $r>2$, in the metric of $\V_r$,
\[
 \W_2(Y_T,Y)\gg_r\frac{(\log T)^{1/r-1}}{\log\log T}.
\]
\end{proposition}

\begin{proof}
Set $P=C\log T\log\log T$ with $C$ sufficiently large, and
$m=\pi(P)$. Consider the $m$-vector of increments
$f(q_\ell)-f(q_{\ell+1})$ over primes $\ell\le P$. The map from
$\V_r$ into $\ell_m^r$ is $1$-Lipschitz by disjointness. For $Y$
the coordinates are $DX(\ell)/\ell$, independent conditional on
$D$. Since $|D|\ge1/\sqrt{2\pi}$, any disk of radius $4\delta/P$
contains any one coordinate with conditional probability at most
$1/16$, for a sufficiently small absolute $\delta>0$. This follows
by bounding the angular length cut out on its circle.

Write $\eta=\delta m^{1/r}/P$. A ball of radius $2\eta$ for the
vector norm requires at least half of the coordinates to lie within
$4\delta/P$ of their respective centers. By the union bound its
probability is at most $2^m(1/16)^{m/2}=2^{-m}$. For $Y_T$ each
coordinate is a difference of values at the cutoffs $b_{\ell-1}$
and $b_\ell$, divided by $\sqrt T$. At fixed $x\le T$ the
derivative in $t$ of $\widetilde S_x(t)$ is $O(T\log T)$, and
the map in $x$ is $1$-Lipschitz. The $b_k$ have bounded derivatives.
Thus the vector is $O(m^{1/r}\sqrt T\log T)$-Lipschitz in $t$.
Its image is covered by $O_\delta(1+T^{3/2}P\log T)$ balls of
radius $\eta$.

By the lower Chebyshev bound $m\gg P/\log P$, we may choose $C$ so
that $m\log 2\ge 3\log T$ for all large $T$. The probability for
the limiting vector to lie in the doubled balls is then
$O_\delta((1+T^{3/2}P\log T)2^{-m})=o(1)$. In any coupling the two
vectors consequently have distance at least $\eta$ with probability
$1-o(1)$. Since $m\asymp\log T$, this proves the bound.
\end{proof}

\subsection{The distribution function of the maximum}\label{sec:dist}

\begin{proof}[Proof of the distribution function estimate in Corollary~\ref{thm:1.2}]
To compare the two distribution functions, we estimate the fourth
moment of the perturbation on the event that the smoothed maximum
lies close to the threshold. Take $r=3$,
$p=1$, $d=0$, $J=N^3$ and $\varepsilon=(K\log K)^{-1/2}$. The common phase drops
out of the maximum. For a vector $z$ of prime phases put
\[
 H_N(z)=\big\|\A_N((z(n)/n)_{n\le N})\big\|_\infty,\qquad
 \mathcal M(a,z)=\sqrt{a/(2\pi)}\,H_N(z).
\]
The displacement on $I_1$ gives $H_N(z)\ge1/2$, and
$H_N(z)\ll\log(2N)$. Write $z_t(\ell)=\ell^{-it}$ and
$y(\ell)=z_t(\ell)e^{i\eta_\ell}$, with the angles of
\eqref{eq:4.3}. Define
\[
 M_N^{\rm ar}=\mathcal M(U_T,z_t),\qquad
 \widetilde M=\mathcal M(U_T^\flat,y),\qquad
 M_N^{\rm ran}=\mathcal M(U^\flat,X).
\]
By Lemma~\ref{thm:4.2} the laws of the last two variables have total
variation distance $O(T^{-1/2})$, since smoothing preserves Haar measure.
Fix $x\in\R$ and set $E_h=\{|\widetilde M-x|\le h\}$ for $h\ge\varepsilon$.
For each fixed $y$ the proportion of bin midpoints $b$ satisfying
$|\mathcal M(b,y)-x|\le h$ is $O(h+J^{-1})=O(h)$, since
$\partial_a\mathcal M(a,y)\gg1$. Apply this bound first to
$M_N^{\rm ran}$, whose height is independent of $X$, and then use total
variation to deduce $\Prob(E_h)\ll h$ uniformly in $x$.

For a nonempty interval $I$ of indices in $[1,N]$ put
\[
 P_I(y,z)=\sum_{n\in I}\frac{y(n)-z(n)}n,\qquad
 \rho_n=T^{-1/4}+\frac{\tau(n)}{n^2}
           \sum_{\ell\mid n}\frac{\nu_\ell(n)^2}{H_\ell^2},
\]
where $\tau$ is the divisor function and $\ell$ runs over primes.
We claim that
\begin{equation}\label{eq:localized-fourth}
 \E\big[\mathbf 1_{E_h}|P_I(y,z_t)|^4\big]
       \ll h\bigg(\sum_{n\in I}\rho_n\bigg)^2 .
\end{equation}
Write $\mu$ for normalized Haar measure on the prime torus. Given $t$,
the density of $y$ with respect to $\mu$ is
$L(y,z_t)$, where
$L(y,z)=\prod_{\ell\le N}J_{H_\ell}(\arg(y(\ell)/z(\ell)))$.
For fixed $y$ consider the trigonometric polynomial in $z$ given by
$R_y(z)=L(y,z)|P_I(y,z)|^4$. By \eqref{eq:4.5} and the frequency count
in Lemma~\ref{thm:4.2}, the sum of the absolute Fourier coefficients
of $L(y,\cdot)$ is at most $e^{CK}$. Multiplication by $|P_I|^4$
increases this bound by at most a factor $O(\log^4(2N))$.
At $z=z_t$ every nonconstant character in $R_y$ has frequency
$\log(a/b)$ up to sign for distinct positive integers
$a,b\le e^{CK}N^2$, since $P_I^2$ and its conjugate contribute at
most a factor $N^2$ to the numerator and denominator, respectively.
Since $|\log(a/b)|\ge1/\max(a,b)$, integration on any height bin
$\mathcal B$ of length $T/J$ in $[T,2T]$ gives
\[
 \frac JT\int_{\mathcal B} R_y(z_t)\,\mathrm dt
 =\int R_y(z)\,\mathrm d\mu(z)
   +O\big(J e^{2CK}N^2\log^4(2N)/T\big).
\]
After decreasing $c_0$ if necessary, the error is $O(T^{-1/2})$
uniformly in $y,I,\mathcal B$. For fixed $y$ the event $E_h$ selects at most $O(hJ)$ bins.
The Haar integral is nonnegative and independent of the bin.
Averaging over the selected bins with weight $1/J$ and then
integrating in $y$ gives
\[
 \E\big[\mathbf 1_{E_h}|P_I(y,z_t)|^4\big]
 \ll h\left(T^{-1/2}+
       \iint L(y,z)|P_I(y,z)|^4\,\mathrm d\mu(z)\,\mathrm d\mu(y)\right).
\]

In this double integral $y$ is Haar and independent of the angles in
$z(\ell)=y(\ell)e^{-i\eta_\ell}$. Thus $P_I=\sum_{n\in I}a_n y(n)$
with $a_n=(1-e^{-i\sum_{\ell\mid n}\nu_\ell(n)\eta_\ell})/n$.
For fixed angles, orthogonality and Cauchy--Schwarz give
\[
 \int\left|\sum_{n\in I}a_n y(n)\right|^4\,\mathrm d\mu(y)
 =\sum_j\left|\sum_{\substack{mn=j\\m,n\in I}}a_m a_n\right|^2
 \le\left(\sum_{n\in I}\tau(n)|a_n|^2\right)^2
\]
since $\tau(mn)\le\tau(m)\tau(n)$. Expanding the fourth power of
the sum of independent centered angles and using \eqref{eq:4.2} gives
$\|a_n\|_4^2\ll n^{-2}\sum_{\ell\mid n}\nu_\ell(n)^2 H_\ell^{-2}$.
Minkowski's inequality in $L^2$ applied to the sum of
$\tau(n)|a_n|^2$ proves \eqref{eq:localized-fourth}, with the term
$T^{-1/4}$ in $\rho_n$ absorbing the Fourier error. Moreover,
\[
 \sum_{n\ge1}\frac{\tau(n)\nu_\ell(n)^2}{n^2}
 \le \left(\sum_{m\ge1}\frac{\tau(m)}{m^2}\right)
     \sum_{j\ge1}\frac{(j+1)j^2}{\ell^{2j}}\ll\ell^{-2}.
\]
Writing $\rho(I)$ for the weight of an interval, we obtain from
the prime sum estimate in Lemma~\ref{thm:4.1}
\[
 \rho(I)=\sum_{n\in I}\rho_n,\qquad
 \rho_*=\rho([1,N])\ll NT^{-1/4}+(K\log K)^{-1}\ll\varepsilon^2.
\]

We next pass to the maximum of the prefixes without losing a
logarithm. Starting with $[1,N]$, remove a weighted median from each
nonempty interval and recurse on its two sides. Choose the median so
that each side has weight at most half that of its parent. At depth
$j$, let $\mathcal C_j$ contain the nonempty left parts and the
median singletons of all intervals split at that depth. These sets
are disjoint, with total weight at most $\rho_*$ and individual weights
at most $2^{-j}\rho_*$. By \eqref{eq:localized-fourth},
\[
 \E\left[\mathbf 1_{E_h}\max_{I\in\mathcal C_j}|P_I(y,z_t)|^4\right]
 \ll h\sum_{I\in\mathcal C_j}\rho(I)^2
 \le h\,2^{-j}\rho_*^2 .
\]
To decompose a prefix, follow the branch containing its last index.
At a right turn take the whole left part and the median. At a left
turn take neither. When the last index is the median, take it and
the left part and stop. This uses at most two sets from each
$\mathcal C_j$, all disjoint.
The triangle inequality in $L^4$ and $\sum_{j\ge0}2^{-j/4}<\infty$
therefore give
\[
 P^*=\max_{1\le n\le N}|P_{[1,n]}(y,z_t)|,\qquad
 \E\big[\mathbf 1_{E_h}(P^*)^4\big]\ll h\rho_*^2 .
\]

Every tail sum of coefficient differences is bounded by $2P^*$,
as is every individual difference. Thus \eqref{eq:2.5} and the
boundedness of $F$ give
\[
 |M_N^{\rm ar}-\widetilde M|\ll P^*+J^{-1}\log(2N).
\]
The second term is $o(\varepsilon)$. Outside $E_\varepsilon$, split
according to $h<|\widetilde M-x|\le2h$ with $h=2^j\varepsilon$,
$j\ge0$. If the two maxima lie on opposite sides of the threshold,
then $P^*\gg h$. Applying Markov's inequality on $E_{2h}$ gives
\[
 \left|\Prob(M_N^{\rm ar}\le x)-\Prob(\widetilde M\le x)\right|
 \ll\varepsilon+\sum_{j\ge0}\frac{\rho_*^2}{(2^j\varepsilon)^3}
 \ll\varepsilon .
\]
Finally, Proposition~\ref{thm:3.2} with $r=3$ and the cost of rounding
$U$ give
\[
 \|M_T-M_N^{\rm ar}\|_2+\|M_\infty-M_N^{\rm ran}\|_2
 \ll N^{-1/2}+J^{-1}\log(2N).
\]
Each truncation error exceeds $\varepsilon$ with probability
$O(1/(N\varepsilon^2))=O((\log K)/K)=o(\varepsilon)$. Combining
the two comparisons with the total variation bound gives, uniformly
in $x$,
\[
 \Prob(M_\infty\le x-2\varepsilon)-O(\varepsilon)
 \le\Prob(M_T\le x)
 \le\Prob(M_\infty\le x+2\varepsilon)+O(\varepsilon).
\]
The density of $M_\infty$ is bounded by $8\sqrt\pi$, as shown after
Corollary~\ref{thm:1.2}. This proves the claim.
\end{proof}

\section{The variation threshold}\label{sec:5}

We prove Theorem~\ref{thm:1.3}. In this section an interval of integers
represents the increment given by the sum over those integers. For a finite
index interval $I$ let
\[
 Q_r(I)=\max_{\mathcal P}\sum_{J\in\mathcal P}
                 \left|\sum_{n\in J}n^{it}\right|^r,
\]
where $\mathcal P$ ranges over partitions into consecutive nonempty integer
intervals. By the polygonal observation of Section~\ref{sec:2},
$Q_r([1,T])=T^{r/2}V_r(Z_T)^r$.

\subsection{A dyadic bound}

For any deterministic interval $I$ of $H$ indices in $[1,T]$ and
$1\le r\le 2$,
\begin{equation}\label{eq:5.1}
 \E Q_r(I)\ll H\sum_{\substack{L\le H\\L\ \mathrm{dyadic}}}L^{r/2-1}.
\end{equation}
In fact the summand for each $L$ bounds the expected maximum contribution
of all disjoint increments of lengths in $[L,2L)$. Divide $I$ into blocks
of $L$ indices, allowing a shorter last block. At most one such increment
starts in each block. Its modulus is at most twice the maximum modulus of a
prefix of the three consecutive blocks beginning there, truncated at the end
of $I$. By Lemma~\ref{thm:2.1} with variation exponent $3$ and coefficients
supported on these blocks, this maximum has second moment $O(L)$. There are
$O(H/L)$ starting blocks. H\"older's inequality and summation give
\eqref{eq:5.1}. For $r<2$ the sum is bounded in terms of $r$, and
single-term increments give the matching lower bound $Q_r([1,T])\ge T$.

The qualification on $I$ matters. For example, take the
$\lfloor\sqrt T/10\rfloor$ indices immediately following
$\lfloor t/(2\pi)\rfloor$. The Taylor estimate in Section~\ref{sec:6}
shows that a single increment already gives $Q_2(I)\gg T$ for every
height, whereas the right side of \eqref{eq:5.1} would be
$O(\sqrt T\log T)$. For a random initial segment we will instead use
monotonicity of $Q_r$ under inclusion in a deterministic interval.

\subsection{The range below two}

For $1\le r<2$ the order of magnitude can be refined to a limit depending
on $U_T$. Put
\[
 g_{r,M}(y)=\max_{1\le m\le M}\frac1m
               \left|\sum_{j=0}^{m-1}e^{ijy}\right|^r,
 \qquad
 g_r(y)=\sup_{M\ge1}g_{r,M}(y).
\]
\begin{proposition}\label{thm:5.1}
For every fixed $1\le r<2$,
\[
 \E\left|T^{r/2-1}V_r(Z_T)^r
       -\int_0^1g_r(U_T/u)\,\mathrm{d}u\right|\longrightarrow 0.
\]
\end{proposition}

\begin{proof}
For $r=1$ both quantities inside the absolute value are identically
one, since $g_1=1$ and $V_1(Z_T)=\sqrt T$. Suppose $1<r<2$.
First restrict the optimum defining $Q_r$ to blocks of length at most $M$
and call it $Q_{r,M}$. Splitting longer increments into singletons and
applying the scale-by-scale estimate in \eqref{eq:5.1} gives
\[
 0\le T^{-1}\E\bigl(Q_r([1,T])-Q_{r,M}([1,T])\bigr)
   \ll_r\sum_{\substack{L>M/2\\L\ \mathrm{dyadic}}}L^{r/2-1}
   \ll_r M^{r/2-1}.
\]
Fix $M$ and $0<\delta<1$. On indices $n\ge\delta T$ a block of length
$m\le M$ starting at $n$ has reward per term
\[
 \frac1m\left|\sum_{j=0}^{m-1}(n+j)^{it}\right|^r
 =\frac1m\left|\sum_{j=0}^{m-1}e^{ijt/n}\right|^r
   +O_{M,\delta}(T^{-1}),
\]
by Taylor's theorem. Let $I_\delta=[\lceil\delta T\rceil,T]\cap\mathbb Z$.
Since $g_{r,M}$ is Lipschitz, the reward of the entire block is at most
$\sum_{j<m}g_{r,M}(t/(n+j))+O_{M,\delta}(m/T)$, with $j$ starting at zero.
Choosing a length maximizing the geometric expression at each new starting
point gives equality up to this error on every complete block. Fewer than
$M$ final terms may be left over, at cost $O_M(1)$. Thus
\[
 \left|Q_{r,M}(I_\delta)-\sum_{n\in I_\delta}g_{r,M}(t/n)\right|
 \ll_{M,\delta}1.
\]
This argument gives asymptotic optimality without assuming a greedy rule is
exactly optimal. After division by $T$ the sum is a Riemann approximation
to $\int_\delta^1g_{r,M}(U_T/u)\,\mathrm{d}u$, uniformly in the height.
The omitted initial portion costs $O_M(\delta+T^{-1})$ after division by
$T$, including the block that crosses its boundary. Let $T\to\infty$ and
then $\delta\downarrow0$.

Finally, the geometric sum bound gives
$g_r(y)\ll_r\operatorname{dist}(y,2\pi\mathbb Z)^{1-r}$ away from
multiples of $2\pi$. This periodic majorant is locally integrable. The
integrals are Lebesgue integrals, so the possible infinite values at the
resonances cause no difficulty. Substituting $y=a/u$ bounds the error of
replacing $g_r$ by $g_{r,M}$ in the integral uniformly for $1\le a\le 2$
by $2\int_1^\infty(g_r-g_{r,M})(y)y^{-2}\,\mathrm{d}y$, which tends to
zero. Letting $M\to\infty$ proves the claim.
\end{proof}

\subsection{Local optimization near a stationary point}

For the rest of the section put $M=\lfloor\log T\rfloor$. For $1\le k\le M$
write
\[
 \mathcal I_k=(b_k,b_{k-1}]\cap\mathbb Z,\qquad
 H_k=\frac{t}{(2\pi k)^2}.
\]
We shall prove that, uniformly for $T\le t\le2T$ and $1\le k\le M$,
\begin{equation}\label{eq:5.2}
 Q_2(\mathcal I_k)=c_* H_k\log H_k+O(H_k).
\end{equation}
The error here is summable over the stationary points with total $O(T)$.
The scale $H_k$ is the reciprocal of the absolute second derivative of
$t\log x$ at $a_k$.

Write $H=H_k$, $a=a_k=2\pi kH$ and $h_n=|n-a|$. We have
$H\gg T/(\log T)^2$ and
\[
 a-b_k=\frac{2\pi kH}{2k+1},\qquad
 b_{k-1}-a=\frac{2\pi kH}{2k-1}\quad(k\ge2).
\]
For $k=1$ we have $b_0-a=T-a\asymp H$. In particular, each side of $a$
has length comparable to $H$ in the interval $(b_k,b_{k-1}]$. We first
consider the two intervals of indices given by
\[
 C\sqrt H\le h_n\le cH,
\]
where $C$ is a large absolute constant and $c$ a small positive one.
Both intervals lie in $\mathcal I_k$ for all sufficiently large $T$.
Read each in order of increasing $h_n$. Reversal on the left preserves
the optimum on that interval since it preserves the sums over the
corresponding blocks of any partition.

For an index $n$ on either side put $h=h_n$ and
$\sigma=\operatorname{sgn}(n-a)$. Then
\begin{equation}\label{eq:5.3}
 \beta(n)=\left|\frac tn-2\pi k\right|
    =\frac{h/H}{1+\sigma h/a}\asymp\frac hH,\qquad
 w(n)=\frac1{\beta(n)}=\frac Hh+\frac{\sigma}{2\pi k}.
\end{equation}
In the chosen order $\beta(n)$ increases and $w(n)$ decreases. We take
$c$ small enough that $\beta(n)\le1/4$ on both intervals.

For $z>0$ write $F_0(z)=4\sin^2(z/2)/z$. Its maximum $c_*$ is attained
at a unique point $z_*$ in $(0,\pi)$. Indeed, for $z\ge\pi$ we have
$F_0(z)\le4/\pi<F_0(2\pi/3)$. On $(0,\pi)$ the derivative of $F_0$ has
the sign of $z-\tan(z/2)$. The latter function is strictly concave,
starts at zero with positive derivative and tends to $-\infty$ at $\pi$.
Thus $\tan(z_*/2)=z_*$. Numerically,
\[
 z_*\approx 2.33112237,\qquad c_*\approx 1.44922271.
\]

Consider a block $J$ of $m$ consecutive indices starting at $n$ and
proceeding in direction $\sigma$, contained in one of the two intervals.
Write
\[
 S(J)=\sum_{\nu\in J}\nu^{it},\qquad W(J)=\sum_{\nu\in J}w(\nu),
 \qquad \beta=\beta(n),\qquad z=m\beta.
\]
Fix a sufficiently large absolute constant $B_0>z_*+1$, as specified
below, and then take $C$ so large that $B_0/C^2$ is sufficiently small.
All subsequent implied constants are independent of $k$, $t$ and $T$.

Suppose first that $z\le B_0$. Then $m\ll B_0H/h$, so
\[
 \frac{m^2}{H}+\frac mh\ll_{B_0}\frac H{h^2},
 \qquad \frac mh\ll\frac{B_0}{C^2}.
\]
Throughout the block $x\asymp a$, whence $|(t\log x)''|\ll 1/H$.
Since $\sigma(t/n-2\pi k)=-\beta$, Taylor's theorem gives
\begin{equation}\label{eq:5.4}
 \begin{aligned}
 \frac{n^{-it}S(J)}m
  &=\frac1m\sum_{j=0}^{m-1}e^{-ij\beta}+O(m^2/H)\\
  &=\int_0^1 e^{-izv}\,\mathrm{d}v+O(\beta+m^2/H).
 \end{aligned}
\end{equation}
The Riemann sum error is $O(z/m)=O(\beta)$. Also, for $0\le j<m$,
\[
 \frac{w(n+\sigma j)}{w(n)}
 =\frac{1+\sigma j/n}{1+j/h}
 =1+O(m/h).
\]
This ratio is at least $1/2$ by our choice of $C$. Thus
$W(J)=(m/\beta)(1+O(m/h))$. Both the normalized sum and the integral in
\eqref{eq:5.4} have modulus at most one. Taking squared moduli and
multiplying by $m^2/W(J)=z(1+O(m/h))$ gives
\begin{equation}\label{eq:5.5}
 \frac{|S(J)|^2}{W(J)}
 = F_0(z)+O_{B_0}\left(\beta+\frac H{h^2}\right).
\end{equation}

It is important to sum this error with its dependence on $h$ intact.
For every $\nu\in J$ we have $h_\nu=h+O(m)\asymp h$. Hence, for any
family of disjoint blocks with $m\beta(n)\le B_0$ on one side,
\begin{equation}\label{eq:5.6}
 \sum_J W(J)\left(\beta(n)+\frac H{h_n^2}\right)
 \ll_{B_0}\sum_{C\sqrt H\le h_\nu\le cH}
        \left(1+\frac{H^2}{h_\nu^3}\right)\ll H,
\end{equation}
where $n$ on the left is the starting index of $J$. The last estimate
follows by integral comparison on a translate of the integer lattice.

If $z>B_0$, the distance of the phase derivative from $2\pi\mathbb Z$
is at least $\beta$ throughout the block. By the Kusmin--Landau
inequality \cite[Theorem~2.1]{GK}, $|S(J)|\le A_0/\beta$ for an absolute
constant $A_0$. The first $m_0=\lfloor B_0/\beta\rfloor$ terms form a
block to which the weight comparison above applies. Each has weight at
least $1/(2\beta)$, and $m_0\ge B_0/(2\beta)$. Consequently
\[
 W(J)\ge\frac{B_0}{4\beta^2},\qquad
 \frac{|S(J)|^2}{W(J)}\le\frac{4A_0^2}{B_0}<c_*,
\]
where we require $B_0>4A_0^2/c_*$. This choice is independent of $C$.
Together with \eqref{eq:5.5} and \eqref{eq:5.6}, this bounds the optimum
on each side by $c_*$ times its total weight plus $O(H)$.

For the reverse bound, at each first unused index $n$ take the integer
$m$ nearest to $z_*/\beta(n)$ and continue until such a block no longer
fits. Each complete block has $z=z_*+O(\beta)$ and $z\le B_0$, so
$F_0(z)=c_*+O(\beta)$. The weighted errors again sum to $O(H)$ by
\eqref{eq:5.6}. If a remainder starts at $n$, its weight is
$O(\beta(n)^{-2})=O(H)$, by monotonicity of $w$ and $h_n\ge C\sqrt H$.
Filling the remainder with singletons proves the lower bound.

By \eqref{eq:5.3} and integral comparison for the shifted harmonic sum,
the two intervals have combined weight
\[
 2H\log\frac{cH}{C\sqrt H}+O(H)=H\log H+O(H).
\]
The central portion $h_n<C\sqrt H$ has squared variation $O(H)$ by
total length. In either outer portion $h_n>cH$ the phase derivative
stays a positive absolute distance from $2\pi\mathbb Z$. Indeed, it is
monotone and lies between $2\pi k$ and the adjacent odd multiple of
$\pi$ on each side, except on the right for $k=1$, where $t/x\ge1$
up to $x=T$. Thus each outer increment is $O(1)$ by the same
first derivative estimate. The two outer portions have $O(H)$ terms
in all, so their total contribution is $O(H)$.

Finally, every sum over a subinterval of $\mathcal I_k$ is $O(\sqrt H)$.
For $|x-a|\le\sqrt H$ use the number of terms. On each remaining side
the distance of $t/x$ from $2\pi\mathbb Z$ is $\gg H^{-1/2}$, so the
first derivative estimate suffices. At most four blocks of a partition
can cross the four cuts between the five portions. Their total squared
contribution is therefore $O(H)$. The remaining blocks in each portion
can be completed to a partition by adding singletons. Conversely, the
separate optimizing partitions can be concatenated. This proves
\eqref{eq:5.2}.

\subsection{Summing over the stationary points}

Put $d_k=\lfloor b_k\rfloor$ for $0\le k\le M$. The cuts at
$d_1,\ldots,d_M$ divide $[1,T]$ into $[1,d_M]$ and the $\mathcal I_k$
with $k\le M$. The first piece is contained in the deterministic
interval $[1,\lceil T/M\rceil]$. By monotonicity and \eqref{eq:5.1},
\[
 \E Q_2([1,d_M])\le\E Q_2([1,\lceil T/M\rceil])
 \ll \frac{T\log(2T)}{M}\ll T.
\]

To estimate increments crossing the cuts, choose an optimizing partition
of $[1,T]$, breaking ties according to a fixed ordering of the finitely
many partitions. Assign each block $J=[i,j]$ crossing at least one cut
to the smallest $k$ with $i\le d_k<j$. For $k>1$ we must have
$j\le d_{k-1}$, since otherwise $i\le d_k\le d_{k-1}<j$ would
contradict the minimality of $k$. Thus
\[
 j\le d_{k-1}\le\frac{T}{\pi(k-1/2)}\le\frac Tk.
\]
The bound $j\le T/k$ also holds for $k=1$. For a dyadic integer $K\le M$
let $\mathcal J_K$ consist of the blocks assigned to $K\le k<2K$.
At most one block crosses any given cut, so $\#\mathcal J_K\le K$.
All these disjoint increments lie in the deterministic prefix of length
$N_K=\lceil T/K\rceil$. Inserting their endpoints $i-1,j$ into a
partition of $[0,N_K]$ and applying H\"older's inequality gives
\[
 \sum_{J\in\mathcal J_K}|S(J)|^2
 \le K^{1/3}\left(\sum_{J\in\mathcal J_K}|S(J)|^3\right)^{2/3}
 \le K^{1/3}V_3\bigl((S_j(t))_{j=0}^{N_K}\bigr)^2 .
\]
This bound holds pointwise for the chosen partition. By
\eqref{eq:2.3} its right-hand side has expectation
$\ll K^{1/3}N_K\ll TK^{-2/3}$. Summing over dyadic $K$ gives $O(T)$.

Deleting all crossing blocks and filling the gaps in each piece by
singletons gives an upper bound for the contribution of the remaining
blocks. Concatenation of the separate partitions gives the reverse
inequality needed for the lower bound. We obtain
\[
 0\le Q_2([1,T])-\sum_{k\le M}Q_2(\mathcal I_k)
 \le Q_2([1,d_M])+
       \sum_{\substack{K\le M\\ K\ \mathrm{dyadic}}}
           \sum_{J\in\mathcal J_K}|S(J)|^2 .
\]
The right-hand side has expectation $O(T)$. Write $\mathcal D_T(t)$ for
the nonnegative difference in the middle. By \eqref{eq:5.2} and
$\sum_{k\le M}H_k\ll T$, uniformly for $T\le t\le2T$,
\[
 \sum_{k\le M}Q_2(\mathcal I_k)
 =c_*\sum_{k\le M}H_k\log H_k+O(T)
 =\frac{c_*t\log T}{4\pi^2}\sum_{k\le M}\frac1{k^2}+O(T)
 =\frac{c_*t}{24}\log T+O(T).
\]
The second equality uses $\sum_{k\ge1}k^{-2}\log(2k)<\infty$.
In the last equality we used $\sum_{k\ge1}k^{-2}=\pi^2/6$ and
$(\log T)/M=O(1)$. Consequently
\[
 V_2(Z_T)^2-\frac{c_*U_T}{24}\log T
 =\frac{\mathcal D_T(t)}{T}+O(1).
\]
The uniform lower bound follows from $\mathcal D_T(t)\ge0$, whereas
\eqref{eq:1.8} follows from $\E \mathcal D_T(t)\ll T$.
As $\E U_T=3/2$, this yields
$\E V_2(Z_T)^2=(c_*/16)\log T+O(1)$. The dependence on the height is
essential for a bounded mean absolute error. Indeed, the reverse triangle
inequality and $\E|U_T-3/2|=1/4$ give
\[
 \E\left|V_2(Z_T)^2-\frac{c_*}{16}\log T\right|
 =\frac{c_*\log T}{24}\E\left|U_T-\frac32\right|+O(1)
 =\frac{c_*}{96}\log T+O(1).
\]

For completeness, this comparison also gives a joint estimate.
With $G_T,G$ as in Section~\ref{sec:3}, the map adjoining $c_*/24$
times the height coordinate is Lipschitz. By \eqref{eq:1.8},
Theorem~\ref{thm:1.4} and $\W_1\le\W_2$, we obtain
\[
 \begin{aligned}
 \W_1\left(\left(G_T,\frac{V_2(Z_T)^2}{\log T}\right),
                 \left(G,\frac{c_*U}{24}\right)\right)
 &\le \frac{C}{\log T}
     +\left(1+\frac{c_*}{24}\right)\W_2(G_T,G)\\
 &\ll_{r,p,d}(\log T\log\log T)^{-1/2}.
 \end{aligned}
\]
The bound is uniform in the deterministic observation points.
In particular, for fixed points we have joint convergence in law.

\section{The original clock and the graph of the limit}\label{sec:6}

\subsection{Dependence on the height}

We prove the remaining assertion of Theorem~\ref{thm:1.4}.
Let $a=t/(2\pi)$ and $c=1/10$. For $a<n\le a+c\sqrt T$,
Taylor's theorem gives
\[
  |t\log n-t\log a-2\pi(n-a)|
      \le \frac{t}{2a^2}(n-a)^2\le 2\pi^2c^2 .
\]
After a common rotation, every summand has real part greater than $0.9$.
Hence the displacement of $Z_T$ over
\[
  I(t)=\bigl[\lfloor a\rfloor/T,\lfloor a+c\sqrt T\rfloor/T\bigr]
\]
has modulus at least $c/2$ for all sufficiently large $T$. Let $\rho_T$
be an increasing homeomorphism of $[0,1]$ independent of $t$. Conditioning
on $\rho_T$ and applying Fubini's theorem, we obtain
\[
  \E|\rho_T^{-1}(I(t))|
     \le \sup_{y\in[0,1]}\Prob\{y\in I(t)\}\ll T^{-1/2},
\]
since $a/T$ has bounded density. Write
$\omega(f,\delta)=\sup_{|s-s'|\le\delta}|f(s)-f(s')|$.
Markov's inequality yields
\[
  \Prob\{\omega(Z_T\circ\rho_T,\delta)\ge c/2\}
        \ge 1-O\bigl((\delta\sqrt T)^{-1}\bigr).
\]
Every compact subset of $C([0,1],\C)$ is uniformly equicontinuous.
Thus the laws have no tight subsequence.

The uniformity in the deterministic observation points in
Theorem~\ref{thm:1.4} has a natural limitation. For $a\in[1,2]$ put
$\alpha_0(a)=1$ and $\alpha_k(a)=a/(2\pi k)$ for $k\ge1$.
Consider the random point $u_T=\alpha_1(U_T)$. Since $B(0)=1/2$,
\eqref{eq:3.2} with $N=1$ gives
\[
 \begin{aligned}
   Z_T(u_T)-Y_T(q_2)&=D_T/2+O(T^{-1/20}),\\
   Y_T(q_1)-Y_T(q_2)&=D_T+O(T^{-1/20}).
 \end{aligned}
\]
The second formula uses \eqref{eq:2.4} at $x=T$.
By Theorem~\ref{thm:1.1} the first difference converges in law to $D/2$.
On the other hand, right continuity in \eqref{eq:1.9} gives
$Z(\alpha_1(U))-Y(q_2)=D$. The moduli of these two limiting variables
have disjoint supports. Thus the joint assertion of Theorem~\ref{thm:1.4}
fails for general observation points depending on the height.

\subsection{A continuous representation of the full graph}

To retain both the jump times and the ordered arcs
(Figure~\ref{fig:2}), set
\[
 H_T(s)=\tfrac12(s+\lambda_T(s)),\qquad R_T=H_T^{-1},\qquad
 \Gamma_T(v)=\bigl(2v-R_T(v),Y_T(R_T(v))\bigr).
\]
Since $2v-R_T(v)=\lambda_T(R_T(v))$, this parametrizes the graph of
$Z_T$ in order. For $a\in[1,2]$ abbreviate $\alpha_k=\alpha_k(a)$.
Set $R_a^*(0)=0$ and, for $k\ge1$, define
\begin{equation}\label{eq:6.1}
 R_a^*(v)=
 \begin{cases}
  2v-\alpha_k,&
   (q_{k+1}+\alpha_k)/2\le v\le(q_k+\alpha_k)/2,\\
  q_k,&
   (q_k+\alpha_k)/2\le v\le(q_k+\alpha_{k-1})/2.
 \end{cases}
\end{equation}
These formulas agree at the endpoints and give a nondecreasing
$2$-Lipschitz map from $[0,1]$ onto itself. Put
\[
 \Gamma(v)=\bigl(2v-R_U^*(v),Y(R_U^*(v))\bigr).
\]
On the first interval in \eqref{eq:6.1}, physical time is fixed at
$\alpha_k(U)$ while the second coordinate follows the arc
\eqref{eq:1.4} from $Z(\alpha_k(U)-)$ to $Z(\alpha_k(U))$. On the
second interval, physical time runs from $\alpha_k(U)$ to
$\alpha_{k-1}(U)$ with the second coordinate fixed at $Y(q_k)$.
For $k\ge2$ this horizontal segment ends at the left limit
$Z(\alpha_{k-1}(U)-)$, where the next arc begins. For $k=1$ it
ends at $Z(1)$.

Give $\R\times\C$ the norm $|(x,z)|=|x|+|z|$. Write
$\V_r(\R\times\C)$ for the closure of the polygonal paths starting at
$(0,0)$ in the $r$-variation norm induced by this norm. As in
Section~\ref{sec:2}, this is a separable Banach space of continuous paths.

\begin{proposition}\label{thm:6.1}
Fix $r>2$, $1\le p<\infty$ and $d\ge0$ as in Theorem~\ref{thm:1.4}.
Let $G_T,G$ be the vectors in that theorem. The parametrized graphs
$\Gamma_T,\Gamma$ take values in $\V_r(\R\times\C)$, and uniformly
over the same deterministic observation points in both vectors,
\[
 \W_2\bigl((G_T,\Gamma_T),(G,\Gamma)\bigr)
     \ll_{r,p,d}(\log T\log\log T)^{-1/2}.
\]
The bound also holds in the uniform norm on the graph coordinate
and for the compact images of the graphs in the Hausdorff metric.
\end{proposition}

\begin{proof}
For a nondecreasing $2$-Lipschitz surjection $R$ of $[0,1]$ onto itself put
\[
 \mathcal P_R(f)(v)=\bigl(2v-R(v), f(R(v))\bigr).
\]
For every $\ell\ge1$, composition with $R$ preserves $\ell$-variation.
Indeed, partitions map to ordered lists with possible repetitions, and
every partition lifts to one by surjectivity. It follows that
\[
 V_\ell(\mathcal P_R(f)-\mathcal P_R(g))=V_\ell(f-g),
 \qquad V_\ell(\mathcal P_R(f))\le 1+V_\ell(f).
\]
Indeed, $2v-R(v)$ is nondecreasing from zero to one. Both $R_a^*$
and $R_T$ are admissible, since $H_T(s')-H_T(s)\ge(s'-s)/2$ for
$s'\ge s$.

Fix $q=(r+2)/2$ and put $\theta=1-q/r>0$. The paths $Y_T$ and $Y$
have finite $q$-variation almost surely with bounded second moments,
by Lemma~\ref{thm:2.1}, the change of time and \eqref{eq:2.7}.
Hence $\Gamma_T=\mathcal P_{R_T}(Y_T)$ and
$\Gamma=\mathcal P_{R_U^*}(Y)$ belong to $\V_r(\R\times\C)$ by the
polygonal approximation in Section~\ref{sec:2}. Their evaluations are
measurable. Indeed, $R_T(v)\le s$ is equivalent to $v\le H_T(s)$,
and \eqref{eq:6.1} is Borel in $(a,v)$. Evaluation of a continuous
path at a variable time is jointly continuous in the uniform topology.
Approximation on deterministic meshes thus gives measurability in
the variation norm as well.

We next show that
\begin{equation}\label{eq:6.2}
 \|R_T-R_{U_T}^*\|_\infty\ll T^{-1/4},
 \qquad
 \|R_a^*-R_b^*\|_\infty\le |a-b|/(2\pi)
 \quad (a,b\in[1,2]).
\end{equation}
The first bound is uniform in $t$. Take $\varepsilon=T^{-1/4}$.
If $s\in I_k$ and $\varepsilon\le r_k(s)\le1-\varepsilon$,
the two values interpolated in \eqref{eq:1.6} lie on opposite sides
of $1/2$. Hence
\[
 \frac{\varepsilon}{2}\le h(w_k(x_t(s)))\le 1-\frac{\varepsilon}{2},
 \qquad
 |\lambda_T(s)-\alpha_k(U_T)|
      =\frac{\sqrt t}{2\pi kT}|w_k(x_t(s))|
      \ll\frac{1}{k\varepsilon\sqrt T}.
\]
By \eqref{eq:6.1}, $R_{U_T}^*((s+\alpha_k(U_T))/2)=s$. Its
$2$-Lipschitz bound therefore gives
\[
 |R_{U_T}^*(H_T(s))-s|\ll T^{-1/4}
\]
on all the indicated subintervals. Every remaining gap in the
$s$-variable has length at most $2\varepsilon$. The map
$R_{U_T}^*\circ H_T$ is nondecreasing and fixes $0$ and $1$, so
comparison at the ends of each gap gives the same bound throughout.
Now $R_T(H_T(s))=s$, proving the first estimate. For the second,
take $v=(s+\alpha_k(a))/2$ with $s\in I_k$. Comparing $R_b^*(v)$
with $R_b^*((s+\alpha_k(b))/2)=s$ gives an error at most
$|\alpha_k(a)-\alpha_k(b)|$. On each constant interval of $R_a^*$
the largest absolute difference occurs at an endpoint by monotonicity
of $R_b^*$. This also covers the final interval since $R_a^*(1)=R_b^*(1)=1$.

For the finite curve in \eqref{eq:2.5} we claim that
\begin{equation}\label{eq:6.3}
 \omega(\A_N(c),\delta)\ll \delta^{1/3}+N\delta
 \qquad (0<\delta\le1,\ |c_k|\le 1/k).
\end{equation}
An interval of length at most $\delta$ has at most two partial blocks.
Each contributes
$O(k^{-1}(k(k+1)\delta)^{1/3})=O(\delta^{1/3})$
by Lemma~\ref{thm:2.2}. The complete blocks with $k\le N$ contribute
at most $(N+1)\delta$ in total since $1/k=(k+1)|I_k|$.
This proves \eqref{eq:6.3}.

Suppose $R,S$ are two such surjections with
$\|R-S\|_\infty\le\delta\le1$. For $f=\A_N(c)$ as in \eqref{eq:6.3},
the uniform norm of $\mathcal P_R(f)-\mathcal P_S(f)$ is at most
$\delta+\omega(f,\delta)$. By \eqref{eq:2.6},
\[
 V_q(f)\ll_q\sum_{k\le N}|c_k|\ll_q\log(2N),
 \qquad
 V_q(\mathcal P_R(f)-\mathcal P_S(f))\le 2+2V_q(f).
\]
Applying \eqref{eq:2.1} to the difference of the graph paths gives
\begin{equation}\label{eq:6.4}
 V_r(\mathcal P_R(f)-\mathcal P_S(f))
 \ll_r (\delta^{1/3}+N\delta)^\theta
           (\log(2N))^{1-\theta}.
\end{equation}
We use this estimate only for changes of clock. With the clock fixed
we have the exact identity for differences above.

Take $K=\lfloor c_0\log T\rfloor$ and $N=K^2$ as in
Section~\ref{sec:4}. Choose a fixed exponent $\kappa$ depending only on
$r,p$ and set
\[
 \kappa>\max\left\{p+2,\frac{3}{2\theta}\right\},
 \qquad J=\lceil N^\kappa\rceil .
\]
The exponent is fixed, so \eqref{eq:4.4} and Lemma~\ref{thm:4.2}
apply with this choice of $J$.
When $\delta\ll J^{-1}$, we have $\delta^{1/3}+N\delta\ll N^{-\kappa/3}$
since $\kappa>3$. Hence the cost in \eqref{eq:6.4} is
$O_r(N^{-\kappa\theta/3}(\log(2N))^{1-\theta})=O_{r,p}(N^{-1/2})$
by $\kappa\theta/3>1/2$. For $\delta\ll T^{-1/4}$ the same final bound
follows directly from \eqref{eq:6.4} since $N\ll(\log T)^2$.

For $c$ as in \eqref{eq:3.4} enlarge the finite model to
\[
 \widehat{\G}_N(a,\omega,z)
  =\bigl(\G_N(a,\omega,z),\mathcal P_{R_a^*}(\A_N(c))\bigr).
\]
As above, the additional coordinate is measurable in the variation
norm. For the arithmetic input, first replace $Y_T$ by $\A_N(c)$
at fixed clock $R_T$ and then change the clock to $R_{U_T}^*$.
By \eqref{eq:6.2} and \eqref{eq:6.4} the resulting error satisfies
\[
 V_r\bigl(\Gamma_T-\mathcal P_{R_{U_T}^*}(\A_N(c))\bigr)
 \le V_r(Y_T-\A_N(c))+O_r(N^{-1/2}).
\]
For the random input the clocks agree, giving exactly
$V_r(Y-\A_N(c))$ with $c$ now formed from $\xi$. Proposition~\ref{thm:3.2}
therefore gives a root mean square error $O_{r,p,d}(N^{-1/2})$ on
each side for the enlarged vectors.

Angular smoothing leaves the clock fixed. Its cost in the new
coordinate equals the cost in the finite curve coordinate of
$\G_N$, so Lemma~\ref{thm:4.1} gives the same root mean square bound
$O_{r,d}((K\log K)^{-1/2})$ for the enlarged model. In replacing the
height $a$ by its bin midpoint, the change in the factor $\sqrt a$
costs $O_r(J^{-1}\log(2N))$ at fixed clock by \eqref{eq:2.6}.
The change in the clock costs $O_{r,p}(N^{-1/2})$ by
\eqref{eq:6.2} and \eqref{eq:6.4}. Together with \eqref{eq:4.4},
this gives a root mean square cost of binning on each side of
\[
 O_{r,p,d}\left(J^{-1/p}+\frac{\log(2N)}{\sqrt J}+N^{-1/2}\right)
 =O_{r,p,d}(K^{-1}).
\]
Finally, the image of $\G_N$ has diameter $O_{r,d}(\log(2N))$
as in Section~\ref{sec:4}. The bound
$V_r(\mathcal P_{R_a^*}(\A_N(c)))\le 1+V_r(\A_N(c))$ and
\eqref{eq:2.6} give the same estimate for the enlarged image.
By Lemma~\ref{thm:4.2}, the binned, smoothed inputs can be coupled
to disagree with probability $O(T^{-1/2})$. This costs
$O_{r,d}(T^{-1/4}\log(2N))$ in quadratic Wasserstein distance.
Summing the estimates by the triangle inequality proves the claim.

On paths starting at zero, the variation norm dominates the uniform
norm. The map taking a continuous path to its image is $1$-Lipschitz
from the uniform metric to the Hausdorff metric. This proves the
remaining assertions. Passing to the image forgets the order in which
the arcs are traversed.
\end{proof}

\FigTwo

Integration in the original time variable gives a continuous limit
with the same rate.

\begin{corollary}\label{thm:6.2}
On $C([0,1],\C)$ with the uniform norm, the quadratic Wasserstein
distance between the paths
\[
 u\longmapsto\int_0^u Z_T(v)\,\mathrm{d}v
 \qquad\text{and}\qquad
 u\longmapsto D\sum_{m\ge1}\frac{X(m)}{m}
                 \left(u-\frac{U}{2\pi m}\right)_+
\]
is $O((\log T\log\log T)^{-1/2})$, where $y_+=\max(y,0)$.
\end{corollary}

\begin{proof}
Integration from zero has operator norm one from $L^1$ to $C$ in
the indicated norms. Integrate finite truncations of \eqref{eq:1.9}
and use the maximal tail estimate following \eqref{eq:2.7}.
The result follows from Theorem~\ref{thm:1.4} with $p=1$ and $r=3$.
\end{proof}

\subsection{Failure of the scalar completed-graph topology}

The scalar Skorokhod $M_2$ topology uses the Hausdorff distance on
completed graphs \cite[Appendix~B]{MV}. For a real c\`adl\`ag function
$f$ the fiber at $u$ is the closed interval with endpoints $f(u-)$
and $f(u)$, with $f(0-)=f(0)$.

\begin{proposition}\label{thm:6.3}
For every fixed $\gamma\in\Torus$, the laws of $\Re(\gamma Z_T)$
have no tight subsequence in the scalar $M_2$ topology.
\end{proposition}

\begin{proof}
Suppose that along a sequence $T\to\infty$ there are heights
$t\in[T,2T]$ for which the graphs converge to the completed graph of
a real c\`adl\`ag function $f$. The converging graphs are uniformly
bounded. Passing to a subsequence, we may assume that
\[
 a_1/T\to\alpha>0,\qquad
 \gamma D_T\to d\ne0,\qquad
 \Re(\gamma Z_T(b_1/T))\to b.
\]
Lemma~\ref{thm:3.1} with $N=1$ and \eqref{eq:2.4} give local uniform
convergence to $b$ on $(2\alpha/3,\alpha)$ and to $b+\Re d$ on
$(\alpha,1)$. Each limiting fiber inside either interval is a singleton,
since sequences approaching an interior point eventually stay inside
a compact subinterval there. By the left limit and right continuity
of $f$, its fiber at $\alpha$ is the closed interval with endpoints
$b$ and $b+\Re d$.

For every fixed $v\in\R$, taking $x=a_1+v\sqrt t/(2\pi)$ in the same
lemma shows that this fiber contains $b+\Re(dB(v))$. With
$\phi=\arg d-\pi/4$, formula \eqref{eq:2.4} gives, as $v\to+\infty$,
\[
 \Re(dB(-v))=
   \frac{|d|}{\sqrt{2\pi}\,v}\cos(\phi-v^2/2)+O(|d|v^{-3}).
\]
Taking $v^2/2=2\pi j+\phi$ and $v^2/2=2\pi j+\phi+\pi$ for large
integers $j$ gives both signs. This contradicts the description of
the fiber, even when $\Re d=0$. By sequential compactness, every
$M_2$-compact set therefore misses all the paths for all sufficiently
large $T$.
\end{proof}

\section{Shorter sums}\label{sec:7}

Harper's moment estimate for a single cutoff, combined with the
variational inequality \eqref{eq:2.2}, gives an exact criterion for
convergence to zero.

\begin{proposition}\label{thm:7.1}
Let $1\le M=M(T)\le T$ be a deterministic integer. Put
\[
 L=\min(M,T/M),\qquad
 Z^{\rm short}_{T,M}(u)=M^{-1/2}\widetilde S_{Mu}(t)
 \quad(0\le u\le1).
\]
For fixed $r>2$ and $0<a<2$ we have
\[
 \bigl(\E V_r(Z^{\rm short}_{T,M})^a\bigr)^{1/a}
       \ll_{r,a} \bigl(\log\log(10L)\bigr)^{-1/4}.
\]
In particular,
\[
 Z^{\rm short}_{T,M}\xrightarrow{\Prob}0\ \text{in }\V_r
 \quad\Longleftrightarrow\quad
 \|Z^{\rm short}_{T,M}\|_\infty\xrightarrow{\Prob}0
 \quad\Longleftrightarrow\quad L\to\infty .
\]
\end{proposition}

\begin{proof}
Choose $b$ with $\max\{a,r/(r-1)\}<b<2$, depending only on $r,a$.
Apply \eqref{eq:2.2} with exponent $b$, $H=M$ and all coefficients
equal to one. Since the polygonal path and its vertices have the
same variation, we obtain
\[
 \E V_r(Z^{\rm short}_{T,M})^b
 \ll_{r,b}\frac{1}{TM^{b/2}}
          \int_{\R}|\Phi(t/T)S_M(t)|^b\,\mathrm{d}t .
\]
For every $A\ge T$, Harper's theorem \cite[Theorem~2]{Harper}
with parameter $b/2$ and symmetry under $t\mapsto -t$ give
\[
 \int_{-A}^A |S_M(t)|^b\,\mathrm{d}t
 \ll_b A M^{b/2}
       \bigl(\log\log(10\min(M,A/M))\bigr)^{-b/4}.
\]
Here $\min(M,A/M)\ge L$. Split the weighted integral into $|t|\le T$
and $2^jT<|t|\le2^{j+1}T$ for $j\ge0$. On the latter intervals
$|\Phi(t/T)|^b\ll_b 2^{-2j}$ by rapid decay, so the factors $2^{j+1}$
from the lengths are summable against these weights. Since the
underlying measure is a probability measure, we obtain
\[
 \bigl(\E V_r(Z^{\rm short}_{T,M})^a\bigr)^{1/a}
 \le \bigl(\E V_r(Z^{\rm short}_{T,M})^b\bigr)^{1/b}
 \ll_{r,a} \bigl(\log\log(10L)\bigr)^{-1/4}.
\]
This proves convergence in probability in $\V_r$ when $L\to\infty$,
and hence also in the uniform norm.

Conversely, if $L$ fails to tend to infinity, we can pass to a
subsequence on which either $M$ stays bounded or $M\ge cT$ for
some fixed $c>0$. In the first case the value at $u=1/M$ has
modulus $M^{-1/2}$. In the second, fix an integer $k>1/(\pi c)$.
Since $a_k\le T/(\pi k)$, the integers
\[
 n_0=\lfloor a_k\rfloor,\qquad
 n_1=\left\lfloor a_k+\frac{\sqrt T}{10k}\right\rfloor
\]
belong to $[0,M]$ for all large $T$, uniformly in $t$. For
$n_0<n\le n_1$ we have
\[
 |t\log n-t\log a_k-2\pi k(n-a_k)|
 \le \frac{t}{2a_k^2}(n-a_k)^2\le\frac{2\pi^2}{100}.
\]
A common rotation makes each real part greater than $0.9$. Thus
the displacement between $n_0/M$ and $n_1/M$ has modulus at least
$0.9(n_1-n_0)/\sqrt M\ge 1/(20k)$ for all large $T$. The supremum
norm is at least half this displacement. Both cases preclude uniform
convergence to zero in probability.
\end{proof}

\begin{remark}
The restrictions on the variation and moment exponents are sharp.
For $1\le r\le2$ the partition into all $M$ steps gives
\[
 V_r(Z^{\rm short}_{T,M})\ge M^{1/r-1/2}\ge1.
\]
For $r>2$ the moment estimate fails at $a=2$ even when $L\to\infty$.
Indeed, expanding the square of the terminal value and integrating
each off-diagonal term yields
\[
 \E|Z^{\rm short}_{T,M}(1)|^2
 =1+O\left(\frac1{TM}\sum_{1\le m<n\le M}
                  \frac1{\log(n/m)}\right)
 =1+O\left(\frac{M\log(2M)}T\right),
\]
since $\log(n/m)\ge(n-m)/n$. Taking $M=\lfloor\sqrt T\rfloor$
makes this tend to one, while $L\to\infty$ and the paths tend to
zero in probability. The terminal modulus is bounded above by both
the uniform norm and the $r$-variation.
\end{remark}

\clearpage
\phantomsection

\bigskip
\begingroup
\small\setlength{\parindent}{0pt}
\begin{minipage}{\linewidth}
\textbf{Zikang Dong}\\
School of Mathematical Sciences, Soochow University,\\
Suzhou 215006, P.~R.~China\\
\href{mailto:zikangdong@gmail.com}{\texttt{zikangdong@gmail.com}}
\end{minipage}\par\medskip
\begin{minipage}{\linewidth}
\textbf{Bin Feng}\\
School of Mathematics and Big Data, Chongqing University of Education,\\
Chongqing 400065, P.~R.~China\\
\href{mailto:binfengcq@163.com}{\texttt{binfengcq@163.com}}
\end{minipage}\par\medskip
\begin{minipage}{\linewidth}
\textbf{Ruihua Wang}\\
School of Fundamental Sciences, Hainan Bielefeld University of Applied Sciences,\\
Danzhou 578101, P.~R.~China\\
\href{mailto:ruih.wan9@gmail.com}{\texttt{ruih.wan9@gmail.com}}
\end{minipage}\par
\endgroup
\end{document}